\documentclass[a4paper,reqno,11pt]{amsart}
\usepackage[T1]{fontenc}
\usepackage[utf8]{inputenc}
\usepackage[english]{babel}

\usepackage{graphicx}
\usepackage{amsmath}
\usepackage{amsthm}
\usepackage{amssymb}
\usepackage{float} 
\usepackage{mathtools}
\usepackage{amsfonts}
\usepackage{mathrsfs}
\usepackage{esint}
\usepackage{quoting}
\usepackage{graphics}
\usepackage{booktabs}
\usepackage{bm}
\usepackage{lmodern}
\usepackage{stmaryrd}
\usepackage{caption}
\usepackage{comment}
\usepackage{enumitem}			
\usepackage{tikz}
\usepackage{pgfplots}
\usepgfplotslibrary{fillbetween}
\usepackage{orcidlink}
\usepackage[mathscr]{euscript}
\usepackage{footmisc} 

\usepackage{hyperref}
\usepackage{bookmark}
\usepackage{cleveref}

\hypersetup{
	colorlinks=true,
	linkcolor=blue,
	citecolor=blue,
	urlcolor=black,
	linktoc=all
}
\usepackage[margin=1.1in]{geometry}

\quotingsetup{font=small}

\theoremstyle{plain}

\theoremstyle{plain}
\newtheorem{theorem}{Theorem}[section]
\numberwithin{equation}{section}	

\newtheorem{theoremA}{Theorem}

\theoremstyle{plain}

\numberwithin{lemma}{section}

\theoremstyle{plain}

\theoremstyle{definition}

\DeclarePairedDelimiter{\norm}{\lVert}{\rVert}		
\DeclarePairedDelimiter{\scal}{\langle}{\rangle}	
\DeclareMathOperator{\spann}{span}
\DeclareMathOperator{\sign}{sign}

\DeclareMathOperator{\Id}{Id}	
\DeclareMathOperator{\dist}{dist}

\newcommand{\E}{\mathcal{E}}
\newcommand{\N}{\mathcal{N}}
\newcommand{\D}{\mathcal{D}}
\newcommand{\Hm}{\mathcal{H}}
\newcommand{\Lm}{\mathcal{L}}
\newcommand{\p}{\partial}
\newcommand{\pphi}{\varphi}
\newcommand{\eps}{\varepsilon}
\newcommand{\R}{\mathbb{R}}

\newcommand{\Om}{\Omega}
\newcommand{\Omrz}{\Omega_R^0}
\newcommand{\Omrd}{\Omega_{R,\delta}}

\newcommand{\lap}[1]{\Delta #1}

\begin{document}
	\title[Absence of uniform nodal domain bounds]{Absence of uniform nodal domain bounds for eigenfunctions of the restricted fractional Laplacian}
	\author[L. Accornero]{Laura Accornero} 
	\address[]{Laura Accornero. Dipartimento di Matematica ‘Federigo Enriques’, Università degli Studi di Milano, Via Cesare Saldini 50, 20133, Milan, Italy}
	\email{laura.accornero@unimi.it}
	\author[A. Enciso]{Alberto Enciso} 
	\address[]{Alberto Enciso. Instituto de Ciencias Matemáticas, Consejo Superior de Investigaciones Científicas, Calle Nicolás Cabrera 13, 28049 Madrid, Spain}
	\email{aenciso@icmat.es}
	%
	
	%
	
	\begin{abstract}
		We prove that for every $s\in(0,1)$ and every integer $N\geq3$, there exists a smooth, bounded, simply connected domain in $\R^2$ for which the second eigenvalue of the restricted fractional Dirichlet Laplacian is simple and the corresponding eigenfunction has at least $N$ ordinary nodal domains. This shows that, in contrast to the classical Dirichlet Laplacian, no Courant-type bound on the number of ordinary nodal domains holds in the restricted fractional setting.
	\end{abstract}
	
	\maketitle
	\tableofcontents
	
	\section{Introduction}\label{Introduction}
	Let $s\in(0,1)$ and let $\Om\subset\R^n$ be a bounded open set. We consider the eigenvalue problem for the restricted fractional Dirichlet Laplacian
	\begin{equation}\label{eigenvalueproblem}
		\begin{cases}
			(-\lap)^s u=\lambda u & \text{in }\Om  ,\\
			u=0 & \text{in }\R^n\setminus\Om  ,
		\end{cases}
	\end{equation}
	where the fractional Laplacian $(-\lap)^s$ is defined, for sufficiently regular functions, by
	\begin{equation*}
		(-\lap)^s u(x)
		=C_{n,s}\mathrm{P.V.}\int_{\R^n}
		\frac{u(x)-u(y)}{|x-y|^{n+2s}}\,dy  ,
	\end{equation*}
	and $C_{n,s}>0$ is chosen so that the Fourier symbol is $|\xi|^{2s}$ for the convention $e^{-ix \cdot \xi}$.
	
	To give a weak formulation of \eqref{eigenvalueproblem}, we introduce the fractional Dirichlet space
	$$\tilde H_0^s(\Om)\coloneq
	\overline{C_c^\infty(\Om)}^{H^s(\R^n)}  ,$$
	and the associated bilinear form
	\begin{equation*}
		\E_s(u,v)\coloneq
		\frac{C_{n,s}}{2}
		\iint_{\R^n\times\R^n}
		\frac{(u(x)-u(y))(v(x)-v(y))}
		{|x-y|^{n+2s}}\,dx\,dy  ,
		\quad u,v\in\tilde H_0^s(\Om)  .
	\end{equation*}
	Recall that if $\Om$ is Lipschitz, then $\tilde H_0^s(\Om)$ consists precisely of the functions in $H^s(\R^n)$ vanishing almost everywhere outside $\Om$ (see \cite[Theorem 3.29]{McLean}), that is,
	\begin{equation}\label{characterizationH0s}
		\tilde H_0^s(\Om)=\{u\in H^s(\R^n): u=0 \ \text{a.e. in } \R^n\setminus\Om\} .
	\end{equation}
	
	A nontrivial function $u\in\tilde H_0^s(\Om)$ is an eigenfunction associated with the eigenvalue $\lambda$ if it is a weak solution to \eqref{eigenvalueproblem}, that is, if
	\begin{equation*}
		\E_s(u,v)=\lambda\int_\Om uv\,dx
		\qquad\forall v\in\tilde H_0^s(\Om)  .
	\end{equation*}
	
	Moreover, every such eigenfunction belongs to $L^\infty(\R^n)$
	(see, for instance, \cite[Remark 3.2]{BrascoParini}). Since
	$\lambda u\in L^\infty(\Om)$, standard interior regularity results
	ensure that $u$ admits a continuous representative in $\Om$.
	
	In view of the continuity of eigenfunctions in $\Om$, we can
	consider their ordinary nodal domains. More precisely, an
	ordinary nodal domain of a continuous real-valued function $u$
	on $\Om$ is a connected component of the set
	$$\{x\in\Om:u(x)\neq0\}  ,$$
	or, equivalently, a connected component of either $\{u>0\}$
	or $\{u<0\}$. We denote by $\N(u)$ the number of ordinary nodal
	domains of $u$.\\
	For the classical Dirichlet Laplacian on a bounded
	connected open set $\Om$, the well-known Courant nodal domain theorem (see \cite{CourantHilbert1953}) states that an eigenfunction associated with the $k$-th eigenvalue has at most $k$ nodal domains, with eigenvalues counted according to their multiplicities, that is
	$$\N(u_k)\leq k  .$$
	
	The study of nodal sets is one of the oldest subjects in spectral geometry, dating back to Chladni's experiments on vibrating plates in the eighteenth century. In the classical setting, Pleijel showed that, on a fixed smooth bounded planar domain, the equality in Courant's nodal domain theorem can hold only for finitely many indices $k$ \cite{Pleijel}.\\
	For fractional Schr\"odinger operators, Frank \cite{Frank} asked whether the number of nodal domains can be bounded in terms of the eigenvalue index. He singled out the fractional Dirichlet Laplacian as a case of particular interest.\\
	When the domain is a ball in $\R^n$, with $n\geq2$, the nodal structure of second eigenfunctions is well understood. For every $s\in(0,1)$, the nodal set of any second eigenfunction inside the ball is the intersection of the ball with a hyperplane passing through its center. Consequently, the second eigenfunction has exactly two ordinary nodal domains \cite{BenediktBobkovDharaGirg}.\\
	Recently, Andrews and Chen \cite{AndrewsChen} constructed a bounded potential on an interval for which the second eigenfunction of the corresponding perturbed restricted half-Laplacian changes sign at least twice. Their proof first analyses, by spectral perturbation, three disjoint intervals corresponding to infinite potential wells, and then passes to finite potential wells through a compactness and energy minimization argument.
	
	We give a negative answer to Frank's question for the restricted fractional Dirichlet Laplacian on planar domains: for every $s\in(0,1)$, the geometry of the domain alone, without any potential, can force the second eigenfunction to have arbitrarily many ordinary nodal domains. More precisely, we prove the following result.
	\begin{theorem}\label{main}
		Let $s\in(0,1)$ and let $N\geq3$ be an integer. There exists a bounded, smooth, simply connected domain $\Om\subset\R^2$ such that the second eigenvalue $\lambda_2(\Om)$ of the restricted fractional Dirichlet Laplacian is simple and any associated eigenfunction $u_2$ satisfies
		$$
		\N(u_2)\geq N .
		$$
	\end{theorem}
	
	We begin by considering the case $N=3$, which already contains the key ideas of the construction.
	
	\begin{theorem}\label{main3}
		Let $s\in(0,1)$. There exists a bounded, smooth, simply connected domain $\Om\subset\R^2$ such that the second eigenvalue $\lambda_2(\Om)$ of the restricted fractional Dirichlet Laplacian is simple and any associated eigenfunction $u_2$ satisfies
		$$
		\N(u_2)\geq 3 .
		$$
	\end{theorem}
	
	The idea behind the proof is to construct a smooth, simply connected domain consisting of three disks joined by two thin tubes. We introduce two parameters: $R$, which controls the mutual distances between the disks, and $\delta$, which controls the width of the tubes. We denote the resulting connected domain by $\Om_{R,\delta}$ and the union of the three disjoint disks by $\Omrz$.
	
	The proof is divided into two parts. We first study the disconnected configuration and show that, for sufficiently large $R$, its second eigenvalue is simple and the corresponding eigenfunction has exactly three ordinary nodal domains. More precisely, we establish the following intermediate result.
	
\begin{theoremA}\label{main3disconnected}
	Let $s\in(0,1)$ and $H>\sqrt3$. For $R>1$, let
	$$
	B_1^R\coloneq B_1\big((-R,0)\big) , \quad
	B_2^R\coloneq B_1\big((0,RH)\big) , \quad
	B_3^R\coloneq B_1\big((R,0)\big) ,
	$$
	and $\Omrz\coloneq B_1^R\cup B_2^R\cup B_3^R\subset\R^2$. Then, for all sufficiently large $R$, the second restricted fractional Dirichlet eigenvalue $\lambda_2(\Omrz)$ is simple. Moreover, up to an overall change of sign, any associated eigenfunction $u_R^0$ satisfies
	$$
	u_R^0>0 \ \text{ in } B_1^R\cup B_3^R  ,
	\qquad
	u_R^0<0 \ \text{ in } B_2^R  .
	$$
	In particular, $\N(u_R^0)=3$.
\end{theoremA}
	We then fix $R$ and let $\delta$ tend to zero. The signs in \Cref{main3disconnected} and the geometry of the connecting tubes will give \Cref{main3}. Finally, we extend the construction to $N$ disks to prove \Cref{main}.\medskip\\
	\indent  To motivate the construction in \Cref{main3disconnected}, we first recall the classical proof of Courant's nodal domain theorem and then explain how its failure in the fractional setting leads to our approach in the case $N=3$. Let $\Om$ be a connected domain, and suppose, by contradiction, that an eigenfunction $u$ associated with the $k$-th Dirichlet eigenvalue $\lambda_k$ has at least $k+1$ nodal domains $\Om_1,\dots,\Om_{k+1}$.
	
	For each $i=1,\dots,k$, let $\psi_i$ be the restriction of $u$ to $\Om_i$, extended by zero outside $\Om_i$. Testing the equation against $\psi_i$ gives $\int_\Omega|\nabla\psi_i|^2=\lambda_k\int_\Omega\psi_i^2$. Since the gradients of distinct pieces are orthogonal almost everywhere, every nonzero combination $f=\sum_{i=1}^kc_i\psi_i$ has Rayleigh quotient $\lambda_k$. If the coefficients are chosen so that $f$ is orthogonal to the first $k-1$ eigenfunctions, the variational characterization 
	\begin{equation*}
		\lambda_k(\Om)=
		\sup_{\substack{S\subset L^2(\Om)\\\dim S=k-1}}
		\inf_{\substack{u\in S^\bot\cap H_0^1(\Om)\\u\neq 0}}
		\frac{\norm{\nabla u}_{L^2(\Om)}^2}
		{\norm{u}_{L^2(\Om)}^2},
	\end{equation*} of $\lambda_k$ shows that $f$ is an eigenfunction. Since $f$ vanishes on $\Omega_{k+1}$, unique continuation gives $f\equiv0$, a contradiction.
	
	For the restricted fractional Laplacian this argument breaks down, because the operator is nonlocal. In particular, the restriction of an eigenfunction to a nodal domain no longer satisfies the eigenvalue equation, and functions with disjoint supports still interact through the energy $\mathcal E_s$.
	
	To illustrate this distinction, consider three disjoint translates $B_j^R$ of the unit disk $B$ with mutual distances of order $R$, and denote their union by $\Omrz$.\\
	For the classical Laplacian the disks are completely decoupled: every combination of their ground states is a first eigenfunction on $\Omega_R^0$, so the first eigenvalue has multiplicity three. In the fractional case, instead, let $\phi_j^R$ be the translated, $L^2$-normalized positive ground states and $\lambda_B=\lambda_1(B)$. Then,
	\begin{equation}\label{energyintro}
		\E_s \left(\sum_{i=1}^3c_i\phi_i^R,\sum_{i=1}^3c_i\phi_i^R\right)
		=\lambda_B\sum_{i=1}^3c_i^2+2\sum_{i<j}c_ic_j \E_s(\phi_i^R,\phi_j^R) ,
	\end{equation}
	where, for $i\neq j$,
	$$
	\E_s(\phi_i^R,\phi_j^R)=-C_{2,s}\int_{B_i^R}\int_{B_j^R}\frac{\phi_i^R(x)\phi_j^R(y)}{|x-y|^{2+2s}} \, dy \, dx<0  .
	$$
	We will show that 
	\begin{equation}\label{energyORintro}
		\E_s(\phi_i^R,\phi_j^R)=O(R^{-2-2s}), \quad i\neq j  .
	\end{equation}
	Hence, since the nonlocal interactions between the disks become increasingly weak, the first eigenvalue on $\Omrz$ is expected to remain close to $\lambda_B$, the first eigenvalue of the decoupled system. More precisely, we will prove that
	\begin{equation}\label{lambda1intro}
		\lambda_1(\Omrz)=\lambda_B+O(R^{-2-2s}) .
	\end{equation}
	
	Let $u_1^R$ denote the $L^2$-normalized positive first eigenfunction on $\Omrz$. Recall that the variational characterization of the second eigenvalue is given by
	\begin{equation}\label{lambda2intro}
		\lambda_2(\Omrz)
		=\min_{\substack{u\in\tilde H_0^s(\Omrz)\setminus\{0\}\\
				u\perp u_1^R}}
		\frac{\E_s(u,u)}{\norm{u}_{L^2(\Omrz)}^2} ,
	\end{equation}
	where orthogonality is understood in $L^2(\Omrz)$.
	
	Since $\lambda_2(\Omrz)\geq\lambda_1(\Omrz)$, it follows from \eqref{lambda1intro} that the minimum in \eqref{lambda2intro} cannot be significantly smaller than $\lambda_B$ for sufficiently large $R$. On the other hand, by \eqref{energyintro} and \eqref{energyORintro}, the Rayleigh quotient of any nonzero linear combination of the three translated ground states differs from $\lambda_B$ by at most $CR^{-2-2s}$. Since these ground states span a three-dimensional subspace, one can choose their coefficients so as to satisfy the orthogonality constraint in \eqref{lambda2intro}. Hence, $\lambda_2(\Omega_R^0)=\lambda_B+O(R^{-2-2s})$.
	
	In contrast, as we will show in \Cref{three_nodal_domains}, any function orthogonal to the three ground states has Rayleigh quotient at least $\lambda_2(B)-CR^{-2-2s}$, and $\lambda_2(B)$ exceeds $\lambda_B$ by a fixed amount, independent of $R$. This suggests that the second eigenfunction on $\Omrz$ should be well approximated by a linear combination of the ground states of the individual disks. In fact, we will show that, as $R\to+\infty$, every $L^2$-normalized second eigenfunction on $\Omrz$ can be approximated in $L^2$ by such a linear combination, whose coefficients are determined, to leading order, by the nonlocal interactions between the disks.\\
	By choosing the relative positions of the disks appropriately, we ensure that these coefficients have the sign pattern $(+,-,+)$, up to an overall change of sign. Using boundary regularity estimates, we then show that the second eigenfunction has the corresponding strict sign on each disk and hence exactly three ordinary nodal domains for sufficiently large $R$.\smallskip\\
	\indent\textbf{Organization of the paper.}
	In \Cref{three_nodal_domains}, we address the case of three
	nodal domains. We first consider the disconnected
	configuration of three disks and establish
	\Cref{main3disconnected} by means of a spectral perturbation
	argument combined with suitable regularity estimates.
	We then connect the disks by thin tubes and study the
	convergence of the eigenvalues and the corresponding
	second eigenfunctions as the width of the tubes tends to
	zero. This convergence, together with the geometry of the
	connected domain, allows us to prove \Cref{main3}.
	
	In \Cref{arbitrary_nodal_domains} we construct the configuration of $N$ disks and study the interaction matrix that determines the choice of the hub radius. We then adapt the arguments of \Cref{three_nodal_domains} to this configuration and prove \Cref{main}.
	\subsection{Notation}
	For any bounded open set $\Om\subset\R^2$, we denote by $L_\Om$ the restricted fractional Dirichlet Laplacian acting on $L^2(\Om)$, with domain
	$$\mathcal{D}(L_\Om)\coloneq \{u \in \tilde H_0^s(\Om) : \exists f \in L^2(\Om) \text{ such that } \E_s(u,v)=\scal{f,v}_{L^2(\Om)} \quad \forall v \in \tilde H_0^s(\Om)\}  .$$
	For every $u \in \D(L_\Om)$, we define $L_\Om u\coloneq f$, where $f$ is uniquely determined by the above identity.
	In particular, 
	\begin{equation*}
		\scal{v,L_\Om u}=\E_s(v,u) \qquad \forall u \in \mathcal{D}(L_\Om) , \forall v \in \tilde H_0^s(\Om)  .
	\end{equation*}

	We denote by $\lambda_k(\Om)$ the $k$-th eigenvalue of $L_\Om$, with eigenvalues counted according to their multiplicities.
	
	We use $\norm{\cdot}$ to denote the Euclidean norm on $\R^n$. Given a real $n\times n$ matrix $E$, we denote by
	\begin{equation*}
		\norm{E}_{\mathrm{op}}
		\coloneq
		\sup_{x\in\R^n\setminus\{0\}}
		\frac{\norm{Ex}}{\norm{x}}
	\end{equation*}
	its operator norm, and by $\sigma(E)$ its spectrum, namely, the set of its eigenvalues. We use the same notation $\norm{\cdot}_{\mathrm{op}}$ for the operator norm of a bounded linear operator between Hilbert spaces. Moreover, throughout the paper, asymptotic estimates involving matrices are understood with respect to the operator norm. More precisely, given two families of matrices $E_R$ and $A_R$, we write
	$$
	E_R=A_R+O(R^{-\alpha})
	$$
	as $R\to+\infty$ if there exists a constant $C>0$, independent of $R$, such that
	$$
	\norm{E_R-A_R}_{\mathrm{op}}\leq CR^{-\alpha}
	$$
	for all sufficiently large $R$.
	
	For any Lebesgue measurable set $A\subset\R^n$, we denote by $|A|$ its Lebesgue measure.
	
	Finally, throughout the paper $C>0$ denotes a generic constant whose value may change from line to line, even within the same estimate.
	\section{The case of three nodal domains}\label{three_nodal_domains}
	\subsection{Construction of the disconnected domain and preliminary definitions}\label{Discconecteddomain}
\begin{figure}[h!]
		\includegraphics[width=0.6\linewidth]{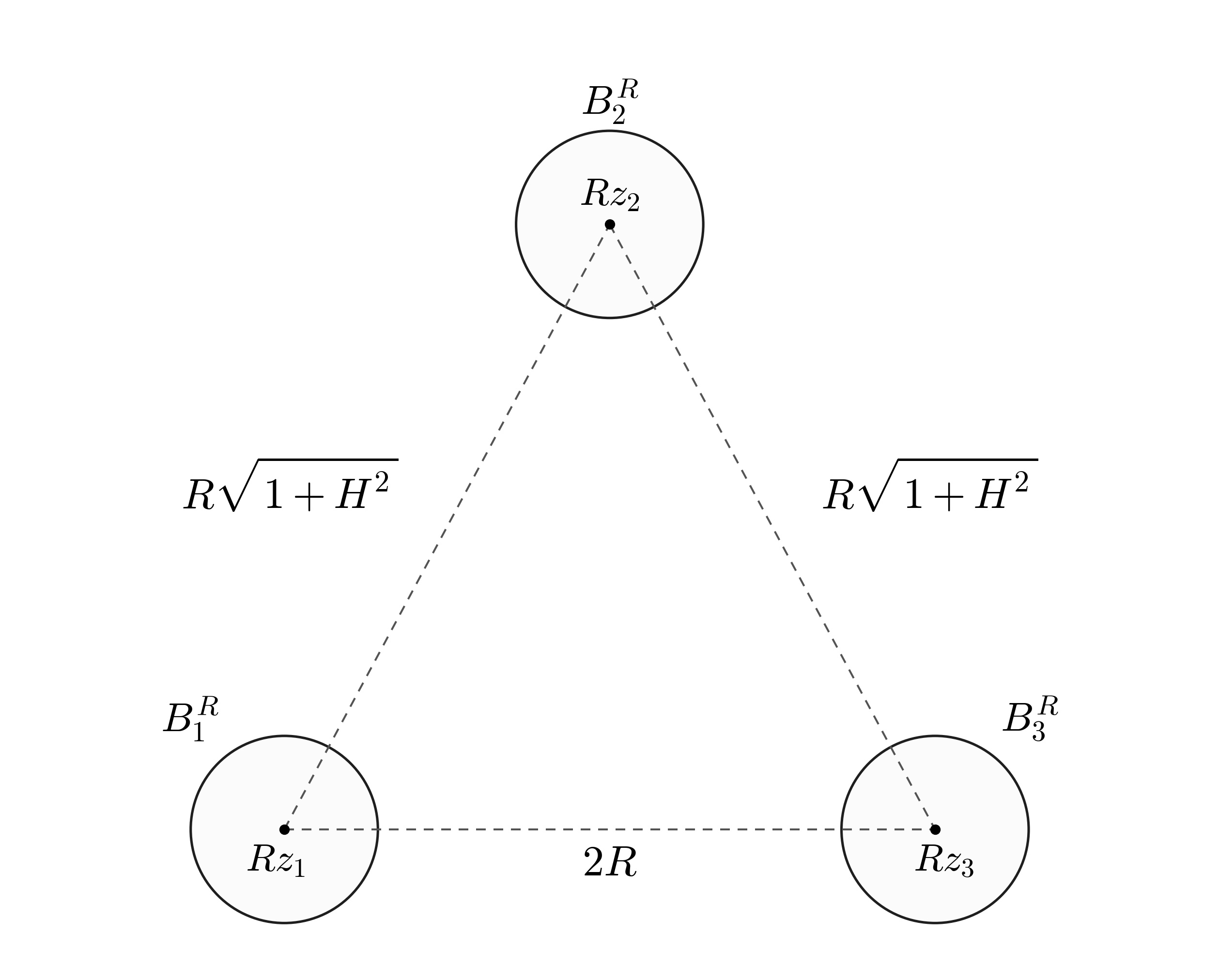}
		\caption{Configuration of the disconnected domain $\Omrz$
			consisting of three unit disks centered at $Rz_1$, $Rz_2$ and $Rz_3$.}
		\label{fig:disks}
	\end{figure}

	We first construct the disconnected domain appearing in \Cref{main3disconnected}. Let $B=B_1(0)\subset \R^2$ be the unit disk, fix a parameter $H>\sqrt 3$, and consider the points
	\begin{equation}\label{zi}
		z_1=(-1,0) , \quad z_2=(0,H) , \quad z_3=(1,0)  .
	\end{equation}
	For $R>1$, define
	\begin{equation*}
		B_j^R\coloneq B_1(Rz_j) \quad \text{and} \quad \Omrz \coloneq B_1^R\cup B_2^R \cup B_3^R  .
	\end{equation*}
	Observe that, by \eqref{zi}, the distances between the points $z_i$ satisfy
	\begin{equation}\label{distzizj}
		|z_1-z_2|=|z_2-z_3|=\sqrt{1+H^2} \quad \text{and} \quad |z_1-z_3|=2  .
	\end{equation}
	Consequently, the distances between the centers of the disks are given by
	\begin{equation*}
		|Rz_1-Rz_3|=2R \quad \text{and} \quad |Rz_1-Rz_2|=|Rz_2-Rz_3|=R\sqrt{1+H^2}  .
	\end{equation*}
	Since the disks have radius one and $H>\sqrt 3$, it follows that
	\begin{equation}\label{distxy}
		|x-y|\geq 2R-2 \qquad \forall x\in B_i^R , y\in B_j^R \text{ with } i\neq j  .
	\end{equation}
	In particular, the disks are pairwise disjoint for $R>1$ (see \Cref{fig:disks}). Moreover, their distances tend to infinity as $R\to+\infty$. Finally, note that
	\begin{equation}\label{area}
		|B_i^R|=\pi \qquad \forall i \in \{1,2,3\} .
	\end{equation}
	
	Let $(\lambda_1(B),\phi)$ be the first restricted fractional Dirichlet eigenpair on $B$, with $\phi$ normalized in $L^2(B)$. Recall that $\lambda_1(B)$ is simple and that $\phi$ can be chosen strictly positive in $B$; see \cite[Theorem~2.8]{BrascoParini}. Thus,
	\begin{equation*}
		\begin{cases}
			(-\lap)^s \phi =\lambda_1(B) \phi & \text{in } B  ,\\
			\phi=0 & \text{in } \R^2\setminus B
		\end{cases} , \quad \norm{\phi}_{L^2(B)}=1  .
	\end{equation*}
	For simplicity, we set $\lambda_B\coloneq\lambda_1(B)$. We then introduce the translated ground states
	\begin{equation}\label{translgrstates}
		\phi_j^R(x)\coloneq \phi(x-Rz_j)  , \quad j=1,2,3  .
	\end{equation}
	By translation invariance of the restricted fractional Laplacian, $\phi_j^R$ is the first eigenfunction of $L_{B_j^R}$. In particular, it satisfies
	\begin{equation}\label{phiiReigenfunction}
		\begin{cases}
			(-\lap)^s \phi_j^R=\lambda_B \phi_j^R & \text{in } B_j^R  ,\\
			\phi_j^R=0 & \text{in } \R^2\setminus B_j^R
		\end{cases}
	\end{equation}
	in the weak sense, namely,
	\begin{equation}\label{phijweakly}
		\E_s(\phi_j^R,\pphi)=\lambda_B\int_{B_j^R} \phi_j^R  \pphi \qquad \forall \pphi \in \tilde H_0^s(B_j^R)  .
	\end{equation}
	Moreover, since $\phi$ is normalized in $L^2(B)$, we have
	$$\norm{\phi_j^R}_{L^2(B_j^R)}=1  .$$
	More generally, since each $B_i^R$ is a translation of the unit disk $B$, the corresponding restricted fractional Dirichlet Laplacians are unitarily equivalent and therefore have the same eigenvalues, counted with multiplicity. Hence,
	\begin{equation*}
		\lambda_k(B_i^R)=\lambda_k(B) \qquad \forall k\geq 1  .
	\end{equation*}
	
	We now introduce the three-dimensional subspace
	\begin{equation}\label{Vr}
		V_R\coloneq \spann\{\phi_1^R,\phi_2^R,\phi_3^R\} .
	\end{equation}
	Note that, since the functions $\phi_i^R$, $i=1,2,3$, are $L^2(\Omrz)$-normalized and have pairwise disjoint supports, they form an orthonormal basis of $V_R$ with respect to the $L^2(\Omrz)$ inner product.\\
	For simplicity of notation, set $L_R\coloneq L_{\Omrz}$. Let $u_R^0$ be a real-valued eigenfunction of $L_R$ associated with the second eigenvalue $\lambda_2(\Omrz)$, normalized so that
	\begin{equation*}
		L_Ru_R^0=\lambda_2(\Omrz)u_R^0  ,
		\qquad \norm{u_R^0}_{L^2(\Omrz)}=1  .
	\end{equation*}
	
	Given $u\in L^2(\Omrz)$, we denote by
	$$u_j\coloneq u_{\mkern 1mu \vrule height 2ex\mkern2mu B_j^R}  , \quad j=1,2,3  ,$$
	its restriction to the disk $B_j^R$. Since the disks are pairwise disjoint, we can identify $u$ with its three components $u_1,u_2,u_3$.
	
	To separate the action of $L_R$ within each disk from the interaction between different disks, we identify $L^2(\Omrz)$ with the Hilbert space
	$$
	\Hm\coloneq L^2(B_1^R)\oplus L^2(B_2^R)\oplus L^2(B_3^R)
	$$
	through the unitary map\begin{equation}\label{identification}
		\begin{aligned}
			U:L^2(\Omrz)&\to\Hm\\
			u&\mapsto Uu\coloneq
			(u_1,u_2,u_3),
		\end{aligned}
	\end{equation}
	where $u_i$ denotes the restriction of $u$ to $B_i^R$.
	We define
	$$
	\Lm_R\coloneq UL_RU^{-1}.
	$$
	Since the closures of the disks are pairwise disjoint,
	by using smooth cutoffs we see that $U$ identifies
	$\tilde H_0^s(\Omrz)$ with the direct sum
	$$
	\bigoplus_{i=1}^3\tilde H_0^s(B_i^R).
	$$
	Expanding the bilinear form $\mathcal E_s$, we obtain
	$$
	\mathcal E_s(U^{-1}u,U^{-1}v)
	=
	\sum_{i=1}^3\mathcal E_s(u_i,v_i)
	+\scal{W_Ru,v}_{\Hm},
	$$
	where each disk component is extended by zero outside
	the corresponding disk and
	\begin{equation}\label{Wr}
		(W_Ru)_i(x)\coloneq
		-C_{2,s}\sum_{j\neq i}
		\int_{B_j^R}\frac{u_j(y)}{|x-y|^p}\,dy,
		\qquad x\in B_i^R,
	\end{equation}
	with $p=2+2s$. Since the disks are at positive distance from one another, the kernels appearing in \eqref{Wr} are bounded.
	Moreover, by the symmetry of these kernels, $W_R$ is
	a bounded self-adjoint operator on $\Hm$.\\
	It follows from the representation theorem for closed
	quadratic forms that
	\begin{equation}\label{decomp}
		\Lm_R=L_R^0+W_R,
	\end{equation}
	where
	$$
	L_R^0\coloneq
	L_{B_1^R}\oplus L_{B_2^R}\oplus L_{B_3^R}
	$$
	is the direct sum of the restricted fractional Dirichlet
	Laplacians on the individual disks, while $W_R$ accounts
	for the nonlocal interactions between the different disks.
	Indeed, $L_R^0$ is the operator associated with the closed form $q_0(u,v)\coloneq\sum_{i=1}^3\E_s(u_i,v_i)$, and the functional $v\mapsto\scal{W_Ru,v}_\Hm$ is bounded on $\Hm$ for every $u\in\Hm$. Hence $v\mapsto\E_s(U^{-1}u,U^{-1}v)$ is bounded in the norm of $\Hm$ if and only if $v\mapsto q_0(u,v)$ is. This gives
	$$
	\mathcal D(\Lm_R)
	=
	\mathcal D(L_R^0)
	=
	\bigoplus_{i=1}^3\mathcal D(L_{B_i^R}).
	$$
	Writing \eqref{decomp} componentwise and recalling \eqref{Wr}, we see that, for every $u\in\mathcal D(L_R)$, the action of $L_R$ on each disk is given by
	\begin{equation}\label{decompexpl}
		(L_Ru)(x)
		=(L_{B_i^R}u_i)(x)
		-C_{2,s}\sum_{j\neq i}
		\int_{B_j^R}\frac{u_j(y)}{|x-y|^p}\,dy,
	\end{equation}
	for almost every $x\in B_i^R$.
	
	Since $U$ is unitary, the operators $\Lm_R$ and $L_R$ are unitarily equivalent. In particular, they have the same spectrum and their associated quadratic forms agree under the identification given by $U$. Indeed, let $v \in \Hm$ belong to the domain of $\Lm_R$ and set $u=U^{-1}v$. Then,
	$$\scal{v,\Lm_R v}_\Hm=\scal{Uu,UL_Ru}_\Hm=\scal{u,L_Ru}_{L^2(\Omrz)} ,$$
	where $\scal{,}_\Hm$ denotes the inner product on $\Hm$, defined by
	$$\scal{h,w}_\Hm=\sum_{i=1}^3 \scal{h_i,w_i}_{L^2(B_i^R)}  .$$
	Throughout the remainder of the proof, we will use the notation $\Lm_R$ and $L_R$ interchangeably whenever the identification through $U$ is understood, and no confusion can arise.
	
	Finally, recalling the definition of $V_R$ in \eqref{Vr}, every $v \in V_R$ can be written as 
	$$v=\sum_{i=1}^3 d_i \phi_i^R$$
	for some coefficients $d_i \in \R$. Hence, from \eqref{phiiReigenfunction} it follows that
	\begin{equation*}
		L_R^0 v =\lambda_B v  ,
	\end{equation*}
	which yields
	\begin{equation}\label{Lr0vw}
		\scal{L_R^0v,w}_\Hm= 0 \qquad \forall v\in V_R , w\in V_R^\bot  .
	\end{equation}
	Moreover, since each operator $L_{B_i^R}$ is self-adjoint, their direct sum $L_R^0$ is also self-adjoint. Therefore,
	\begin{equation}\label{vLr0w}
		\scal{v,L_R^0w}_\Hm= 0 \qquad \forall v\in V_R , w\in \D(L_R^0)\cap V_R^\bot  .
	\end{equation}
	\subsection{Proof of \Cref{main3disconnected}}
	The proof of \Cref{main3disconnected} is divided into five steps. We first compute the interactions between the disks and the matrix $A$ representing the compression of $L_R$ to $V_R$ (Steps 1 and 2). We then show that the first three eigenvalues of $L_R$ are approximated by those of $A$ (Step 3), and deduce that $u_R^0$ is $L^2$-close to a linear combination of the ground states $\phi_j^R$ whose coefficients have the sign pattern $(+,-,+)$ (Step 4). Finally, boundary regularity estimates transfer this sign information to $u_R^0$ itself, pointwise on each disk (Step 5).
	
	\begin{proof}[Proof of \Cref{main3disconnected}]
		\textbf{Step 1:} Computation of the interactions between disks.\medskip\\
		First, taking $\pphi=\phi_j^R$ in \eqref{phijweakly}, we obtain
		\begin{equation}\label{energyphij}
			\E_s(\phi_j^R,\phi_j^R)=\lambda_B  .
		\end{equation}
		We now show that, as the disks become increasingly separated, that is, as $R\to+\infty$, they interact weakly. More precisely, we prove that
		\begin{equation}\label{interdisks}
			\E_s(\phi_i^R,\phi_j^R)=-C_{2,s}m_\phi^2 R^{-(2+2s)}|z_i-z_j|^{-(2+2s)}+O(R^{-(3+2s)})  , \quad i\neq j  ,
		\end{equation}
		where
		$$m_\phi\coloneq \int_B \phi(x)\, dx  .$$
		Indeed, for $i\neq j$, we have
		$$\E_s(\phi_i^R,\phi_j^R)=-C_{2,s}\int_{B_i^R}\int_{B_j^R} \frac{\phi_i^R(x)\phi_j^R(y)}{|x-y|^{2+2s}}\, dy \, dx  .$$
		Making the change of variables
		$$x=Rz_i+\xi, \quad y=Rz_j+\eta , \quad \xi,\eta \in B$$
		and recalling the definition of the translated ground states in \eqref{translgrstates}, we obtain
		\begin{equation}\label{energygrstates}
			\E_s(\phi_i^R,\phi_j^R)=-C_{2,s}R^{-(2+2s)}\int_{B}\int_{B} \frac{\phi(\xi)\phi(\eta)}{|z_i-z_j+R^{-1}(\xi-\eta)|^{2+2s}}\, d\eta \, d\xi  .
		\end{equation}
		Recall that $p=2+2s$. The function $w\mapsto|w|^{-p}$ is smooth away from the origin, with gradient of modulus $p|w|^{-p-1}$. Since $z_i\neq z_j$ and $|\xi-\eta|/R\leq2/R$ for $\xi,\eta\in B$, the mean value theorem gives, for $R\geq4/|z_i-z_j|$,
			$$\left|\left|z_i-z_j+\frac{\xi-\eta}{R}\right|^{-p}-|z_i-z_j|^{-p}\right|\leq \frac 2 R \frac{p}{(|z_i-z_j|/2)^{p+1}}  ,$$
			uniformly in $\xi,\eta\in B$. Therefore,
			\begin{equation}\label{eqgr1}
				\left|z_i-z_j+\frac{\xi-\eta}{R}\right|^{-p}=|z_i-z_j|^{-p}+O(R^{-1}) .
			\end{equation}
		
		On the other hand, recalling the definition of $m_\phi$ and using the positivity of $\phi$, Tonelli's theorem yields
		\begin{equation}\label{mphi2}
			\int_B \int_B \phi(\xi)\phi(\eta)\, d\eta \, d\xi =m_\phi^2  .
		\end{equation}
		Finally, substituting \eqref{eqgr1} into \eqref{energygrstates} and using \eqref{mphi2}, we conclude that
		$$\E_s(\phi_i^R,\phi_j^R)=-C_{2,s}m_\phi^2 R^{-p}|z_i-z_j|^{-p}+O(R^{-p-1})  ,$$
		which proves \eqref{interdisks}.\medskip\\
		\textbf{Step 2:} Restriction of $L_R$ to the 3-dimensional space $V_R$.\medskip\\
		We now study the operator obtained by projecting $L_R$ onto the subspace $V_R$.
		Let
		$$P:L^2(\Omrz)\to V_R$$
		denote the orthogonal projection onto $V_R$, and let $A$ be the $3\times 3$ matrix representing the restriction of $PL_RP$ to $V_R$ with respect to the orthonormal basis $\{\phi_1^R,\phi_2^R,\phi_3^R\}$. Since $P$ is self-adjoint and $P\phi_i^R=\phi_i^R$, $i=1,2,3$, the entries of $A$ are given by
		\begin{equation*}
			(A)_{ij}=\E_s(\phi_i^R,\phi_j^R)  .
		\end{equation*}
		Combining \eqref{energyphij} and \eqref{interdisks}, we obtain the asymptotic expansion
		\begin{equation}\label{A}
			A=\lambda_B I+R^{-p}M+E_R  ,
		\end{equation}
		where $E_R \in \R^{3\times 3}$ is a symmetric matrix satisfying
		\begin{equation}\label{ER}
			\norm{E_R}_{\mathrm{op}}=O(R^{-p-1}) ,
		\end{equation} 
		$I$ denotes the three-dimensional identity matrix and $M$ is the symmetric matrix whose entries are given by
		$$M_{ij}=-C_{2,s}m_\phi^2 |z_i-z_j|^{-p} \quad \text{for } i\neq j$$
		and
		$$M_{ii}=0 .$$
		Recalling the distances between the points $z_i$ given in \eqref{distzizj}, we can write $M$ explicitly as
		$$M=\begin{pmatrix}
			0 & -b & -a\\
			-b & 0 & -b\\
			-a & -b & 0
		\end{pmatrix}  ,$$
		where
		\begin{equation}\label{ab}
			a \coloneq C_{2,s}m_\phi^2 2^{-p} \quad \text{and} \quad b\coloneq C_{2,s}m_\phi^2 (1+H^2)^{-p/2}  .
		\end{equation}
		
		Let $\alpha_j$, $j=1,2,3$, denote the eigenvalues of $A$, arranged in nondecreasing order, so that
		\begin{equation*}
			\alpha_1\leq \alpha_2\leq \alpha_3  .
		\end{equation*}
		Recall that for any two real symmetric $n\times n$ matrices $S$ and $E$, Weyl's inequality states that
		\begin{equation}\label{Weyls}
			|\lambda_j(S+E)-\lambda_j(S)|\leq \norm{E}_{\mathrm{op}} \qquad 	\forall j =1,\dots,n  .
		\end{equation} 
		Applying \eqref{Weyls} to \eqref{A} with $S=\lambda_B I +R^{-p}M$ and $E=E_R$, and recalling \eqref{ER}, we obtain
		\begin{equation}\label{alphaj}
			\alpha_j = \lambda_B+R^{-p}\nu_j+O(R^{-p-1}) ,
		\end{equation}
		where $\nu_j$, $j=1,2,3$, denote the eigenvalues of $M$ arranged in nondecreasing order.\medskip\\
		\textbf{Step 3:} Approximation of the first three eigenvalues of $L_R$.\medskip\\
		We now show that the first three eigenvalues of $L_R$ on $\Omrz$ can be approximated by the eigenvalues of the matrix $A$. More precisely, we prove that
		\begin{equation}\label{lambdaj}
			\lambda_j(\Omrz)=\lambda_B+R^{-p}\nu_j+O(R^{-p-1})  , \quad j=1,2,3  .
		\end{equation}
		To this end, we establish suitable upper and lower bounds for $\lambda_j(\Omrz)$ in terms of the corresponding eigenvalues $\alpha_j$ of $A$.
		
		Fix $j \in\{1,2,3\}$. By the Courant--Fischer min-max principle, we have
		\begin{equation}\label{minmaxcourant}
			\lambda_j(\Omrz)=\inf_{\substack{S\subset \tilde H^s_0(\Omrz)\\\dim S=j}}\sup_{u \in S\setminus\{0\}} \frac{\E_s(u,u)}{\norm{u}_{L^2(\Omrz)}^2} 
		\end{equation}
		or, equivalently, 
		\begin{equation}\label{minmaxcourant1}
			\lambda_j(\Omrz)=\sup_{\substack{S\subset L^2(\Omrz)\\\dim S=j-1}}\inf_{\substack{u \in S^\bot\cap \tilde H_0^s(\Omrz)\\ u\neq 0}} \frac{\E_s(u,u)}{\norm{u}_{L^2(\Omrz)}^2}  .
		\end{equation}
		Under the unitary identification \eqref{identification} we continue to denote the projection and its range by $P$ and $V_R$.
		Write
		$$
		\gamma=\lambda_2(B)-\lambda_B>0,\qquad\omega=\norm{W_R}_{\mathrm{op}}.
		$$
		
		We first show that
		\begin{equation}\label{normWr}
			\omega=O(R^{-p}).
		\end{equation}
		To this end, recall the definition of $W_R$ in \eqref{Wr}. For $i\neq j$, consider the operator
		$$
		\begin{aligned}
			W_{ij}:L^2(B_j^R)&\to L^2(B_i^R)\\
			v&\mapsto W_{ij}v  ,
		\end{aligned}
		$$
		defined by
		$$(W_{ij}v)(x)\coloneq -C_{2,s}\int_{B_j^R}\frac{v(y)}{|x-y|^p}\, dy  , \quad x\in B_i^R  .$$
		Then, for every $u=(u_1,u_2,u_3)\in\Hm$, the components of $W_Ru$ can be written as
		\begin{equation*}
			(W_Ru)_i=\sum_{j\neq i}W_{ij}u_j  , \quad i=1,2,3  .
		\end{equation*}
		Consequently,
		\begin{equation}\label{omega}
			\omega \leq \sum_{i\neq j} \norm{W_{ij}}_{\mathrm{op}}  .
		\end{equation}
		The Hilbert--Schmidt estimate gives
		\begin{align*}
			\norm{W_{ij}}_{\mathrm{op}}^2
			&\leq C_{2,s}^2\int_{B_i^R}\!\int_{B_j^R}
			\frac{dy\,dx}{|x-y|^{2p}}\\
			&\leq C_{2,s}^2 |B_i^R||B_j^R|
			\dist(B_i^R,B_j^R)^{-2p}.
		\end{align*}
		Hence, since the sum in \eqref{omega} has finitely many terms, independent of $R$, \eqref{distxy}, \eqref{area} and \eqref{omega} yield \eqref{normWr}.
		
		For the upper bound on $\lambda_j(\Omrz)$, let $\{q^{(k)}\}_{k=1}^3$ be an orthonormal basis of $\R^3$ consisting of eigenvectors of $A$, with $q^{(k)}$ associated with the eigenvalue $\alpha_k$. For each $k=1,2,3$, define
		$$\psi_k\coloneq\sum_{i=1}^3 q_i^{(k)}\phi_i^R  .$$
		Then, $\{\psi_k\}_{k=1}^3$ is an orthonormal basis of $V_R$, and
		\begin{equation}\label{PLrPpsik}
			PL_RP\psi_k=\alpha_k\psi_k  .
		\end{equation}
		Now, choose
		$$S_{j}=\spann\{\psi_1,\dots,\psi_{j}\}  .$$
		Fix $v \in S_j\setminus\{0\}$. Then, we can write
		$$v=\sum_{k=1}^j c_k\psi_k  .$$
		Moreover, since $v \in V_R$, we have $Pv=v$. Thus, recalling that $P$ is self-adjoint and using \eqref{PLrPpsik}, we obtain
		\begin{align*}
			\E_s(v,v)=\scal{v,L_Rv}_{L^2(\Omrz)}&=\scal{v,PL_RPv}_{L^2(\Omrz)}\\
			&=\sum_{k=1}^j \alpha_k |c_k|^2  .
		\end{align*}
		Consequently, since $\alpha_k\leq \alpha_j$ for $k\leq j$ and $\norm{v}_{L^2(\Omrz)}^2=\sum_{k=1}^j|c_k|^2$, we get
		$$ \frac{\E_s(v,v)}{\norm{v}_{L^2(\Omrz)}^2}\leq \alpha_j  .$$
		Hence, using $S_j$ as a test space in \eqref{minmaxcourant}, we conclude that
		\begin{equation}\label{upperbound}
			\lambda_j(\Omrz)\leq \alpha_j  .
		\end{equation}
		
		For the converse, take $u \in \tilde H_0^s(\Omrz)$ with $u\perp S_{j-1}$, and write $u=v+w$ with $v=Pu$ and $w\perp V_R$. Then,
		\begin{equation}\label{Euu}
			\E_s(u,u)=\E_s(v,v)+2\E_s(v,w)+\E_s(w,w) .
		\end{equation}
		Note that, since $S_{j-1}\subset V_R$, we have 
		$$\scal{v,\psi_k}=\scal{u,P\psi_k}_\Hm =\scal{u,\psi_k}_\Hm=0 \quad \text{for } k<j .$$
		Thus, $v\in\spann\{\psi_j,\dots,\psi_3\}$ and, arguing as above, we obtain 
		\begin{equation}\label{Evv}
			\E_s(v,v)\geq\alpha_j\norm{v}_\Hm^2.
		\end{equation}
		Since $\phi_i^R\in V_R$, the orthogonality $w\perp V_R$ means that each restriction $w_i$, extended by zero, is orthogonal to $\phi_i^R$ in $L^2(B_i^R)$. Each $v_i$ is a multiple of $\phi_i^R$, so the weak equation \eqref{phijweakly} gives $\E_s(v_i,w_i)=0$. Consequently,
		\begin{equation}\label{Evw}
			\E_s(v,w)=\scal{W_Rv,w}_\Hm,
		\end{equation}
		and
		\begin{equation*}
			\E_s(w,w)=\sum_i\E_s(w_i,w_i)+\scal{W_Rw,w}_\Hm .
		\end{equation*}
		Moreover, since $w_i\perp\phi_i^R$, the variational characterization \eqref{minmaxcourant1} of $\lambda_2(B_i^R)=\lambda_2(B)$ gives
		\begin{equation}\label{Lr0wrwr}
			\sum_i\E_s(w_i,w_i)\geq(\lambda_B+\gamma)\norm{w}_\Hm^2,
		\end{equation}
		and therefore
		\begin{equation}\label{Eww}
			\E_s(w,w)\geq (\lambda_B+\gamma)\norm{w}_\Hm^2+\scal{W_Rw,w}_\Hm.
		\end{equation}
		By \eqref{alphaj} and \eqref{normWr}, we have $\omega+|\alpha_j-\lambda_B|\leq\gamma/2$ for $R$ sufficiently large.
		
		Substituting \eqref{Evv}, \eqref{Evw} and \eqref{Eww} into \eqref{Euu}, using $\norm{u}_\Hm^2=\norm{v}_\Hm^2+\norm{w}_\Hm^2$, we obtain
		\begin{align*}
			\E_s(u,u)-\alpha_j\norm{u}_\Hm^2
			&\geq(\lambda_B+\gamma-\omega-\alpha_j)\norm{w}_\Hm^2
			-2\omega\norm{v}_\Hm\norm{w}_\Hm\\
			&\geq \tfrac{\gamma}{4}\norm{w}_\Hm^2-2\omega\norm{v}_\Hm\norm{w}_\Hm
			\geq -\tfrac{4\omega^2}{\gamma}\norm{u}_\Hm^2 ,
		\end{align*}
		where the last inequality follows by completing the square in $\norm{w}_\Hm$. Hence, taking the infimum over $u\perp S_{j-1}$ of norm one, and then using $S_{j-1}$ as a test space in \eqref{minmaxcourant1}, gives
		\begin{equation}\label{lowerbound}
			\lambda_j(\Omrz)-\alpha_j\geq -\frac{4\omega^2}{\gamma}.
		\end{equation}
		
		Thus, combining \eqref{upperbound} and \eqref{lowerbound}, we obtain
		\begin{equation}\label{lambdajminalphaj}
			0\leq\alpha_j-\lambda_j(\Omrz)\leq \frac{4\omega^2}{\gamma},
		\end{equation}
		and hence, by \eqref{normWr}, we conclude that
		\begin{equation*}
			\lambda_j(\Omrz)=\alpha_j+O(R^{-2p})  , \quad j=1,2,3  .
		\end{equation*}
		Recalling the asymptotic expansion \eqref{alphaj} and observing that $2p>p+1$, we obtain
		$$\lambda_j(\Omrz)=\lambda_B+R^{-p}\nu_j+O(R^{-p-1})  , \quad j=1,2,3  ,$$
		which proves \eqref{lambdaj}.\medskip\\
		\textbf{Step 4:} Approximation of the second eigenfunction $u_R^0$ by the ground states of the three disks.\medskip\\
		We first determine the second eigenvector of $M$.\\
		A direct computation shows that the eigenvalues of $M$ are
		$$\{\nu_1,\nu_2,\nu_3\}=\{\nu_-,\nu_+,a\} ,$$
		where $a$ is defined in \eqref{ab} and
		$$\nu_{\pm}=\frac{-a\pm\sqrt{a^2+8b^2}}{2} ,$$
		with $b$ also defined in \eqref{ab}. Since $H>\sqrt{3}$, we have $b<a$, and therefore
		$$\nu_-<0<\nu_+<a .$$
		In particular, the eigenvalues of $M$ are simple.
		Moreover, recalling \eqref{lambdaj}, we deduce that
		$$
		\lambda_1(\Omrz)<\lambda_2(\Omrz)<\lambda_3(\Omrz)
		$$
		for sufficiently large $R$. In particular, $\lambda_2(\Omrz)$ is simple.
		
		An eigenvector of $M$ associated with its second eigenvalue $\nu_2=\nu_+$ is given by
		$$q\coloneq k\left(1,-\frac{2b}{\nu_+},1\right) ,$$
		where $k>0$ is chosen so that $\norm{q}=1$. Consequently,
		\begin{equation}\label{signq}
			\sign q=(+,-,+).
		\end{equation}
		
		Our next goal is to show that an eigenfunction $u_R^0$ associated with $\lambda_2(\Omrz)$, normalized so that $\norm{u_R^0}_{L^2(\Omrz)}=1$, can be approximated by a linear combination of the ground states $\phi_j^R$, $j=1,2,3$. More precisely, we prove that, after a suitable choice of sign for $u_R^0$, it admits the decomposition
		\begin{equation}\label{approx}
			\begin{multlined}
				u_R^0 =\sum_{j=1}^3 c_j(R)\phi_j^R+w_R  ,\\ 
				\text{where } w_R \in V_R^\bot  , \ c_j(R)=q_j+O(R^{-1}) \ \text{and} \ \norm{w_R}_{L^2(\Omrz)}=O(R^{-p})  .
			\end{multlined}
		\end{equation}
		
		To this end, consider the orthogonal decomposition
		\begin{equation*}
			u_R^0=Pu_R^0+(\Id-P)u_R^0  .
		\end{equation*}
		Since $Pu_R^0\in V_R$, there exist coefficients $c_1(R),c_2(R),c_3(R)\in\R$ such that
		\begin{equation*}
			v_R\coloneq Pu_R^0 =\sum_{j=1}^3 c_j(R)\phi_j^R  .
		\end{equation*}
		Setting $w_R\coloneq(\Id-P)u_R^0$, we obtain
		\begin{equation}\label{decompur0}
			u_R^0=v_R+w_R  .
		\end{equation}
		By construction, $v_R\in V_R$ and $w_R\in V_R^\bot$.\medskip\\
		\indent We first establish the estimate
		\begin{equation}\label{normwr}
			\norm{w_R}_{L^2(\Omrz)}=O(R^{-p})  .
		\end{equation}
		Set $c(R)=(c_1(R),c_2(R),c_3(R))^\top$ and $\lambda=\lambda_2(\Omrz)$. Testing
		\begin{equation}\label{ur0secondeig}
			\Lm_Ru_R^0=\lambda u_R^0
		\end{equation}
		against $w_R$ and using \eqref{decompur0} and \eqref{Lr0vw}, we obtain
		$$
		\scal{L_R^0w_R,w_R}_\Hm-\lambda\norm{w_R}_\Hm^2
		=-\scal{W_Ru_R^0,w_R}_\Hm .
		$$
		By \eqref{Lr0wrwr} and $\norm{u_R^0}_{L^2(\Omrz)}=1$, it follows that
		$$
		(\lambda_B+\gamma-\lambda)\norm{w_R}_\Hm^2
		\leq |\scal{W_Ru_R^0,w_R}|\leq\omega\norm{w_R}_\Hm .
		$$
		Since, by \eqref{lambdaj}, $\lambda\to\lambda_B$, the coefficient on the left is at least $\gamma/2$ for large $R$. This proves \eqref{normwr}.\smallskip\\
		\indent We now turn to the coefficients $c_j(R)$. Our goal is to prove that
		\begin{equation}\label{normcminq}
			\norm{c(R)-q}=O(R^{-1})  .
		\end{equation}
		To this end, decompose $c(R)$ into its component along $q$ and its orthogonal complement as
		\begin{equation}\label{crdecomp}
			c(R)=tq+b_R  ,
		\end{equation}
		where
		$$t\coloneq\scal{c(R),q} \quad \text{and} \quad b_R\coloneq c(R)-tq  .$$
		By construction, $b_R$ is orthogonal to $q$. To establish \eqref{normcminq}, it suffices to prove that
		\begin{equation}\label{normbr}
			\norm{b_R}=O(R^{-1})
		\end{equation}
		and, after choosing the sign of $u_R^0$ appropriately,
		\begin{equation}\label{t}
			t=1+O(R^{-2})  .
		\end{equation}
		Indeed, \eqref{crdecomp} gives $c(R)-q=(t-1)q+b_R$ and, since $\norm{q}=1$, we obtain
		$$\norm{c(R)-q}\leq |t-1|\norm{q}+\norm{b_R}=O(R^{-1})  ,$$
		which establishes \eqref{normcminq}. In particular,
		$$c_j(R)=q_j+O(R^{-1})  , \quad j=1,2,3  .$$
		Together with \eqref{normwr} and the decomposition \eqref{decompur0}, this completes the proof of \eqref{approx}.\medskip\\
		\indent We begin by proving \eqref{normbr}. 
		Since $M$ is real and symmetric, there exists an orthonormal basis $\{m^{(1)},q,m^{(3)}\}$ of $\R^3$, where $m^{(1)}$ and $m^{(3)}$ are eigenvectors associated with $\nu_1$ and $\nu_3$, respectively. Since $b_R$ is orthogonal to $q$, we can write $b_R=d_1m^{(1)}+d_3m^{(3)}$ for some $d_1,d_3\in\R$, and hence
		$$(M-\nu_2I)b_R=d_1(\nu_1-\nu_2)m^{(1)}+d_3(\nu_3-\nu_2)m^{(3)}  .$$
		Set $\delta_M:=\min\{\nu_2-\nu_1,\nu_3-\nu_2\}$, which is positive because the eigenvalues of $M$ are simple. By orthonormality,
		$$
		\norm{(M-\nu_2I)b_R}^2=d_1^2(\nu_1-\nu_2)^2+d_3^2(\nu_3-\nu_2)^2\geq\delta_M^2(d_1^2+d_3^2)=\delta_M^2\norm{b_R}^2.
		$$
		Since $(M-\nu_2I)q=0$, \eqref{crdecomp} gives $(M-\nu_2I)b_R=(M-\nu_2I)c(R)$, and therefore
		\begin{equation*}
			\norm{b_R}\leq \frac{1}{\delta_M}\norm{(M-\nu_2I)c(R)}  .
		\end{equation*}
		Thus, \eqref{normbr} follows once we show that
		\begin{equation}\label{normM-nu2Icr}
			\norm{(M-\nu_2I)c(R)}=O(R^{-1})  .
		\end{equation}
		
		To this end, apply the orthogonal projection $P$ onto $V_R$ to the eigenvalue equation \eqref{ur0secondeig}. Since $PL_R^0w_R=0$ by \eqref{vLr0w}, using the decompositions \eqref{decomp} and \eqref{decompur0}, we obtain
		$$
		(P\Lm_RP-\lambda I)v_R=-PW_R w_R .
		$$
		In the orthonormal basis $\{\phi_i^R\}_{i=1}^3$ of $V_R$, the vector $v_R$ has coordinates $c(R)$ and $P\mathcal L_RP|_{V_R}$ is represented by $A$. Hence, it follows that
		$$
		\norm{(A-\lambda I)c(R)}=\norm{PW_Rw_R}_\Hm\leq\omega\norm{w_R}_\Hm=O(R^{-2p}),
		$$
		where we have used $\norm{P}_{\mathrm{op}}\leq 1$, \eqref{normWr} and \eqref{normwr}.
		On the other hand, \eqref{A} and \eqref{lambdaj} give
		$$
		R^p(A-\lambda I)=M-\nu_2 I+O(R^{-1}).
		$$
		Since $\norm{c(R)}=\norm{v_R}_\Hm\leq1$ and $p>1$, it follows that
		$$
		\norm{(M-\nu_2 I)c(R)}\leq C R^{-p}+C R^{-1}\norm{c(R)}=O(R^{-1}),
		$$
		which proves \eqref{normM-nu2Icr}.\smallskip\\
		\indent It remains to prove \eqref{t}. Since $\norm{u_R^0}_\Hm=1$, orthogonality in both decompositions \eqref{decompur0} and \eqref{crdecomp} gives
		$$
		1=\norm{u_R^0}_\Hm^2=\norm{w_R}_\Hm^2+\norm{c(R)}^2
		=\norm{w_R}_\Hm^2+t^2+\norm{b_R}^2 .
		$$
		Thus, by \eqref{normwr} and \eqref{normbr}, $t^2=1+O(R^{-2})$. For large $R$ we may orient $u_R^0$ so that $t>0$. Then $t=1+O(R^{-2})$, which is \eqref{t}.\medskip\\
		\textbf{Step 5:} From $L^2$ approximation to strict pointwise sign properties.\medskip\\
		We now show that, for sufficiently large $R$, the second eigenfunction $u_R^0$ has the desired sign on each of the three disks. To this end, we use the boundary regularity result stated in \cite[Theorem 1.2]{RosOtonSerra2014} and the fractional Hopf lemma \cite[Lemma 1.2]{GrecoServadei}, together with the approximation established in Step 4.\\
		Define
		\begin{equation*}
			w_i\coloneq {w_R}_{\mkern 1mu \vrule height 2ex\mkern2mu B_i^R} \quad \text{and} \quad d_i(x)\coloneq \dist(x,\R^2\setminus B_i^R)  , \quad i=1,2,3  .
		\end{equation*}
		Fix $i\in\{1,2,3\}$ and let $u_i$ denote the restriction of $u_R^0$ to $B_i^R$. Restricting the eigenvalue equation \eqref{ur0secondeig} to $B_i^R$ and recalling the decomposition \eqref{Wr} and \eqref{decompexpl}, we obtain
		\begin{equation}\label{eqrestr}
			(L_{B_i^R}-\lambda_2(\Omrz))u_i=F_i  ,
		\end{equation}
		where 
		\begin{equation}\label{Fi}
			F_i(x)\coloneq -(W_Ru_R^0)_i(x)  , \quad x\in B_i^R  .
		\end{equation}
		By \eqref{approx}, we have
		$$u_i=c_i(R)\phi_i^R+w_i  .$$
		Let $Q_i$ be the orthogonal projection onto the orthogonal complement of $\phi_i^R$, given by
		$$
		Q_i f=f-\scal{f,\phi_i^R}_{L^2(B_i^R)}\phi_i^R,\qquad f\in L^2(B_i^R).
		$$
		In particular, since $c_i(R)=\scal{u_i,\phi_i^R}_{L^2(B_i^R)}$, we have
		\begin{equation}\label{Qiui}
			Q_i u_i=w_i .
		\end{equation}
		Moreover, $Q_i$ commutes with $L_{B_i^R}$. Indeed, for every $f\in\D(L_{B_i^R})$, self-adjointness and \eqref{phiiReigenfunction} give
		$$
		\scal{L_{B_i^R}f,\phi_i^R}
		=\scal{f,L_{B_i^R}\phi_i^R}
		=\lambda_B\scal{f,\phi_i^R} ,
		$$
		and therefore $Q_iL_{B_i^R}f=L_{B_i^R}Q_if$. Applying $Q_i$ to \eqref{eqrestr} and using \eqref{Qiui}, we obtain
		\begin{equation}\label{eqrestr2}
			(L_{B_i^R}-\lambda_2(\Omrz))w_i=Q_iF_i .
		\end{equation}
		Equivalently, $w_i$ satisfies
		\begin{equation}\label{pbwi}
			\begin{cases}
				(-\lap)^s w_i=\lambda_2(\Omrz)w_i+Q_iF_i & \text{in } B_i^R  ,\\
				w_i=0 & \text{in } \R^2\setminus B_i^R
			\end{cases}
		\end{equation}
		in the weak sense. 
		
		Our next goal is to establish the uniform estimate
		\begin{equation}\label{rhsLinfty}
			\norm{\lambda_2(\Omrz)w_i+Q_iF_i}_{L^\infty(B_i^R)}\leq CR^{-p}  .
		\end{equation}
		Once this estimate is proved, we can apply \cite[Theorem 1.2]{RosOtonSerra2014} to \eqref{pbwi} and conclude that $w_i/d_i^s$ extends to a function in $C^\alpha(\overline{B_i^R})$ with
		\begin{equation}\label{estnormwidis}
			\norm*{\frac{w_i}{d_i^s}}_{C^\alpha(\overline{B_i^R})}\leq CR^{-p}  ,
		\end{equation}
		for some $\alpha\in(0,\min\{s,1-s\})$. Since all the disks are translates of $B$, both $\alpha$ and $C$ can be chosen independently of $R$ and $i$.
		
		We first estimate $F_i$. By \eqref{Fi}, \eqref{Wr}, \eqref{distxy} and \eqref{area}, for $x\in B_i^R$ we have
		\begin{align*}
			|F_i(x)|&\leq C_{2,s}\sum_{j\neq i}\int_{B_j^R}
			\frac{|u_R^0(y)|}{|x-y|^p}\,dy\\
			&\leq CR^{-p}\sum_{j\neq i}\norm{u_R^0}_{L^2(B_j^R)} .
		\end{align*}
		Since $\norm{u_R^0}_\Hm=1$, this gives
		\begin{equation}\label{normFi}
			\norm{F_i}_{L^\infty(B_i^R)}\leq CR^{-p}.
		\end{equation}
		Next, note that
		$$
		|\scal{F_i,\phi_i^R}_{L^2(B_i^R)}|
		\leq\norm{F_i}_{L^\infty(B_i^R)}\norm{\phi_i^R}_{L^1(B_i^R)} .
		$$
		By the definition of $Q_i$, this gives
		\begin{equation*}
			\norm{Q_iF_i}_{L^\infty(B_i^R)}\leq
			\big(1+\norm{\phi_i^R}_{L^1(B_i^R)}\norm{\phi_i^R}_{L^\infty(B_i^R)}\big)\norm{F_i}_{L^\infty(B_i^R)} .
		\end{equation*}
		The two norms of the translated ground state are independent of $R$ and $i$. Combined with \eqref{normFi}, this yields
		\begin{equation}\label{normQiFi}
			\norm{Q_iF_i}_{L^\infty(B_i^R)}\leq CR^{-p}.
		\end{equation}
	
		It remains to show that $w_i$ decays at the same rate. For each fixed $R$, \cite[Remark 3.2]{BrascoParini} shows that $u_R^0$ and $\phi_i^R$ are bounded. Hence $w_i=u_i-c_i(R)\phi_i^R$, extended by zero outside $B_i^R$, is bounded as well. This suffices to apply \cite[Proposition 1.1]{RosOtonSerra2014} to \eqref{pbwi}. Let $\Lambda$ be an upper bound for $\lambda_2(\Omrz)$ for large $R$, which exists by \eqref{lambdaj}. We obtain
		\begin{equation}\label{holderwi}
			[w_i]_{C^s(\R^2)}\leq C\big(\Lambda\norm{w_i}_{L^\infty(B_i^R)}+\norm{Q_iF_i}_{L^\infty(B_i^R)}\big),
		\end{equation}
		where, again by translation invariance, $C$ is independent of $R$ and $i$.\\
		Now, fix $\rho>0$ and $x \in \R^2$. For every $y\in B_\rho(x)$, we have
		$$
		|w_i(x)|\leq |w_i(y)|+[w_i]_{C^s(\R^2)}|x-y|^s .
		$$
		Note that the inequality holds even when $B_\rho(x)$ is not contained in $B_i^R$, since $w_i$ is extended by zero outside $B_i^R$.
		Then, integrating over $y\in B_\rho(x)$ and applying the Cauchy–Schwarz inequality yields
		$$
		|w_i(x)|\leq \frac{\norm{w_i}_{L^2(B_i^R)}}{\rho\sqrt{\pi}}
		+\rho^s[w_i]_{C^s(\R^2)} .
		$$
		Taking the supremum over $x$ and using \eqref{holderwi}, we obtain
		$$
		(1-C\Lambda\rho^s)\norm{w_i}_{L^\infty(B_i^R)}
		\leq\frac{\norm{w_i}_{L^2(B_i^R)}}{\rho\sqrt{\pi}}+C\rho^s\norm{Q_iF_i}_{L^\infty(B_i^R)} .
		$$
		We now choose $\rho>0$ independently of $R$ so that $C\Lambda\rho^s\leq 1/2$. Hence, dividing by the coefficient on the left yields
		\begin{equation}\label{normwi}
			\norm{w_i}_{L^\infty(B_i^R)}\leq C\big(\norm{w_i}_{L^2(B_i^R)}+\norm{Q_iF_i}_{L^\infty(B_i^R)}\big).
		\end{equation}
		Since $\norm{w_i}_{L^2(B_i^R)}\leq\norm{w_R}_\Hm$, we deduce from \eqref{normwr} and \eqref{normQiFi} that
		\begin{equation}\label{normwiR}
			\norm{w_i}_{L^\infty(B_i^R)}\leq CR^{-p}.
		\end{equation}
		
		Finally, \eqref{normQiFi} and \eqref{normwiR} give
		$$
		\norm{\lambda_2(\Omega_R^0)w_i+Q_iF_i}_{L^\infty(B_i^R)}\leq\Lambda\norm{w_i}_{L^\infty(B_i^R)}+\norm{Q_iF_i}_{L^\infty(B_i^R)}\leq CR^{-p},
		$$
		which is \eqref{rhsLinfty}.
		
		Now, note that by \cite[Theorem 1.2]{RosOtonSerra2014}, $\phi_i^R/d_i^s$ extends continuously to $\overline{B_i^R}$. Moreover, \cite[Corollary 1.6(a)]{RosOtonSerra2014} gives that $\phi_i^R$ is continuous on $\mathbb R^2$ and it is of class $C^\beta$ in $B_i^R$ for some noninteger $\beta>2s$. Thus, $$(-\lap)^s\phi_i^R=\lambda_B\phi_i^R>0$$
		holds pointwise in $B_i^R$. In the open disk, the quotient $\phi_i^R/d_i^s$ is positive because $\phi_i^R>0$ and $d_i>0$. At boundary points we use the fractional Hopf lemma \cite[Lemma 1.2(ii)]{GrecoServadei}, taking $B_i^R$ itself as the interior tangent ball at each boundary point. It shows that $\phi_i^R/d_i^s$ stays bounded away from zero near each boundary point, so the continuous extension is positive on $\partial B_i^R$ as well. Thus $\phi_i^R/d_i^s$ is a continuous, strictly positive function on the compact set $\overline{B_i^R}$, and it attains a positive minimum, which yields
		\begin{equation}\label{hopfprinc}
			\frac{\phi_i^R(x)}{d_i^s(x)}\geq c_0>0
			\quad \text{for every } x\in \overline{B_i^R}  ,
		\end{equation}
		where, by translation invariance, the constant $c_0$ can be chosen independently of $R$ and $i$.
		
		On the other hand, by \eqref{signq} every entry of $q$ is nonzero, with $q_1,q_3>0$ and $q_2<0$. Set $\varepsilon_0:=\tfrac12\min_j|q_j|>0$. By \eqref{normcminq}, $|c_j(R)-q_j|\leq\varepsilon_0$ for $R$ sufficiently large, and therefore 
		\begin{equation}\label{estcoeff}
			\min\{c_1(R),c_3(R)\}\geq\eps_0 \quad \text{and} \quad c_2(R)\leq-\eps_0  .
		\end{equation}
		
		By continuity, the decomposition \eqref{approx} holds pointwise in each disk. Upon division by $d_i^s$, both terms on the right extend continuously to the closed disk. For $i=1,3$, we 
		deduce from \eqref{estnormwidis}, \eqref{hopfprinc} and \eqref{estcoeff} that
		\begin{align*}
			\frac{u_R^0(x)}{d_i^s(x)}
			&=c_i(R)\frac{\phi_i^R(x)}{d_i^s(x)}+\frac{w_i(x)}{d_i^s(x)}\\
			&\geq \eps_0c_0-CR^{-p}  , \quad x\in B_i^R  .
		\end{align*}
		Since $\eps_0c_0>0$, for sufficiently large $R$ we conclude that
		$$\frac{u_R^0(x)}{d_i^s(x)}>0 \qquad \forall x\in B_i^R  , \quad i=1,3  .$$
		Similarly, for $i=2$, using \eqref{estcoeff}, we obtain
		\begin{equation}\label{strictnegativity}
			\begin{aligned}
				\frac{u_R^0(x)}{d_2^s(x)}
				&=c_2(R)\frac{\phi_2^R(x)}{d_2^s(x)}+\frac{w_2(x)}{d_2^s(x)}\\
				&\leq-\eps_0c_0+CR^{-p}  , \quad x\in\overline{B_2^R}  .
			\end{aligned}
		\end{equation}
		As $d_i>0$ in $B_i^R$, we have
		$$
		u_R^0>0\quad\text{in } B_1^R\cup B_3^R,\qquad
		u_R^0<0\quad\text{in } B_2^R.
		$$
		Therefore, $u_R^0$ has three ordinary nodal domains, corresponding to the three disjoint disks, which concludes the proof.
	\end{proof}
	\subsection{From the disconnected to the connected configuration}\label{Discconectedtoconn}
	We now connect the three disks $B_1^R$, $B_2^R$ and $B_3^R$
	by two sufficiently thin tubes, obtaining a smooth, bounded,
	simply connected domain.  Our aim is to exploit the convergence
	of the eigenvalues and the locally uniform convergence of the
	corresponding second eigenfunctions in $\Omrz$, together with
	suitable boundary regularity estimates, as the tube width tends to zero. Combining these facts with the sign properties of $u_R^0$, we will show that the second eigenfunction on the connected domain has at least three ordinary nodal domains.\medskip\\
	\indent We begin by describing the geometric construction.\\
	Fix two smooth, simple, disjoint curves $\gamma_{12}$
	and $\gamma_{23}$, joining $B_1^R$ to $B_2^R$ and $B_2^R$
	to $B_3^R$, respectively. We assume that each curve meets
	only the two disks it connects, at its endpoints, and that
	the curves meet the boundary of the middle disk at two
	distinct points
	$$
	q_{12},q_{23}\in\p B_2^R .
	$$
	For sufficiently small $\delta>0$, we construct a smooth connected
	domain $\Om_{R,\delta}$ by thickening the fixed connecting
	curves into smooth tubes of width $\delta$. The construction is arranged so that
	$$
	\Omrz\subset\Om_{R,\delta} ,
	$$
	and the tubes provide the only connections between the disks. More precisely, we assume that the curves meet the circles transversally, and we define $\Omrd$ as the union of $\Omrz$ with the open $\delta/2$-neighborhoods of $\gamma_{12}$ and $\gamma_{23}$, with the resulting corners smoothed outwards in disjoint neighborhoods of diameter $O(\delta)$. In particular, for sufficiently small $\delta$:
	\begin{enumerate}[label=(P\arabic*)]
		\item\label{P1} $\Omrd$ is a smooth, bounded, simply connected domain, and all the domains $\Omrd$ are contained in a fixed ball $B_*$;
		\item\label{P2} $|\Omrd\setminus\Omrz|\to0$ as $\delta\to0$;
		\item\label{P3} there exists $C>0$, independent of $\delta$, such that every point of $\Omrd\setminus{}B_2^R$ lies at distance less than $C\delta$ from the set $\overline{B_1^R}\cup\overline{B_3^R}\cup\gamma_{12}\cup\gamma_{23}$.
	\end{enumerate}
	
	We shall prove that, after a suitable choice of sign, any normalized second eigenfunction $u_{R,\delta}$ of $L_{\Om_{R,\delta}}$ converges to the normalized second eigenfunction $u_R^0$ of $L_{\Omrz}$ uniformly on compact subsets of $\Omrz$, namely,
	$$
	u_{R,\delta}\longrightarrow u_R^0
	\qquad\text{uniformly on every compact }K\subset\Omrz
	$$
	as $\delta\to0$.\\
	\begin{figure}[t!]
		\includegraphics[width=0.5\linewidth]{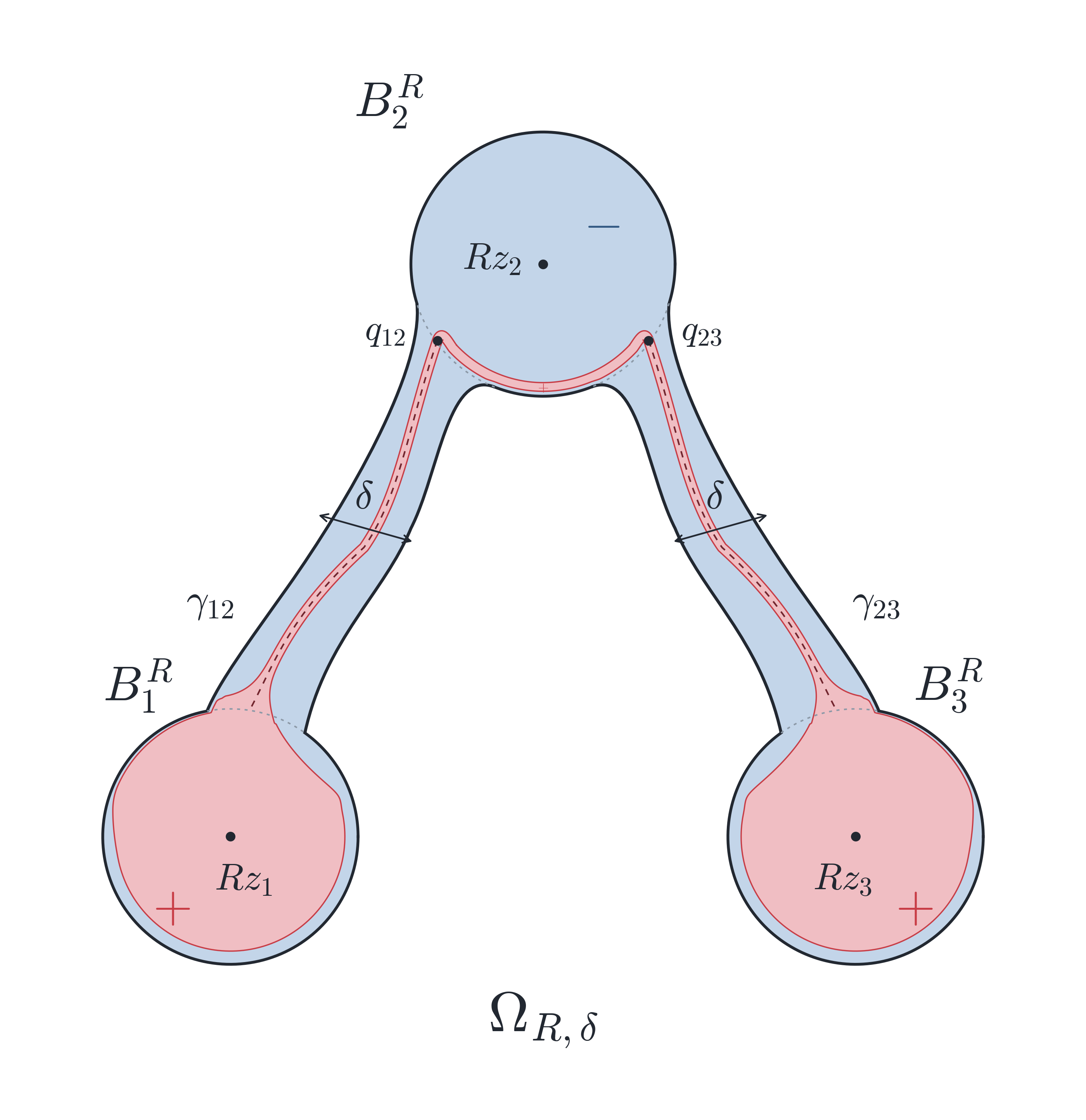}
		\caption{A positive corridor connecting the positive regions in $B_1^R$ and $B_3^R$ through the middle disk $B_2^R$.
			For a fixed $\delta>0$, such a corridor could, a priori, also extend into the interior of $B_2^R$. As $\delta\to0$, however, uniform convergence
			on compact subsets to a strictly negative function in $B_2^R$ forces any positive corridor inside this disk to lie in an arbitrarily thin boundary layer.}
		\label{fig:corridoiopositivo}
	\end{figure}
	By \Cref{main3disconnected}, $u_R^0$ is strictly positive in $B_1^R\cup B_3^R$ and strictly negative in $B_2^R$. Since the convergence is only locally uniform, this does not exclude that $u_{R,\delta}$ develops a narrow positive corridor near $\p B_2^R$ connecting the positive regions in $B_1^R$ and $B_3^R$ (see Figure~\ref{fig:corridoiopositivo}). To rule out this possibility, we introduce a fixed crosscut $\Sigma$ in the middle disk that every path joining the two outer disks must cross, and we show that $u_{R,\delta}<0$ on $\Sigma\cap\Omrd$.
	
\begin{figure}
		\includegraphics[width=0.5\linewidth]{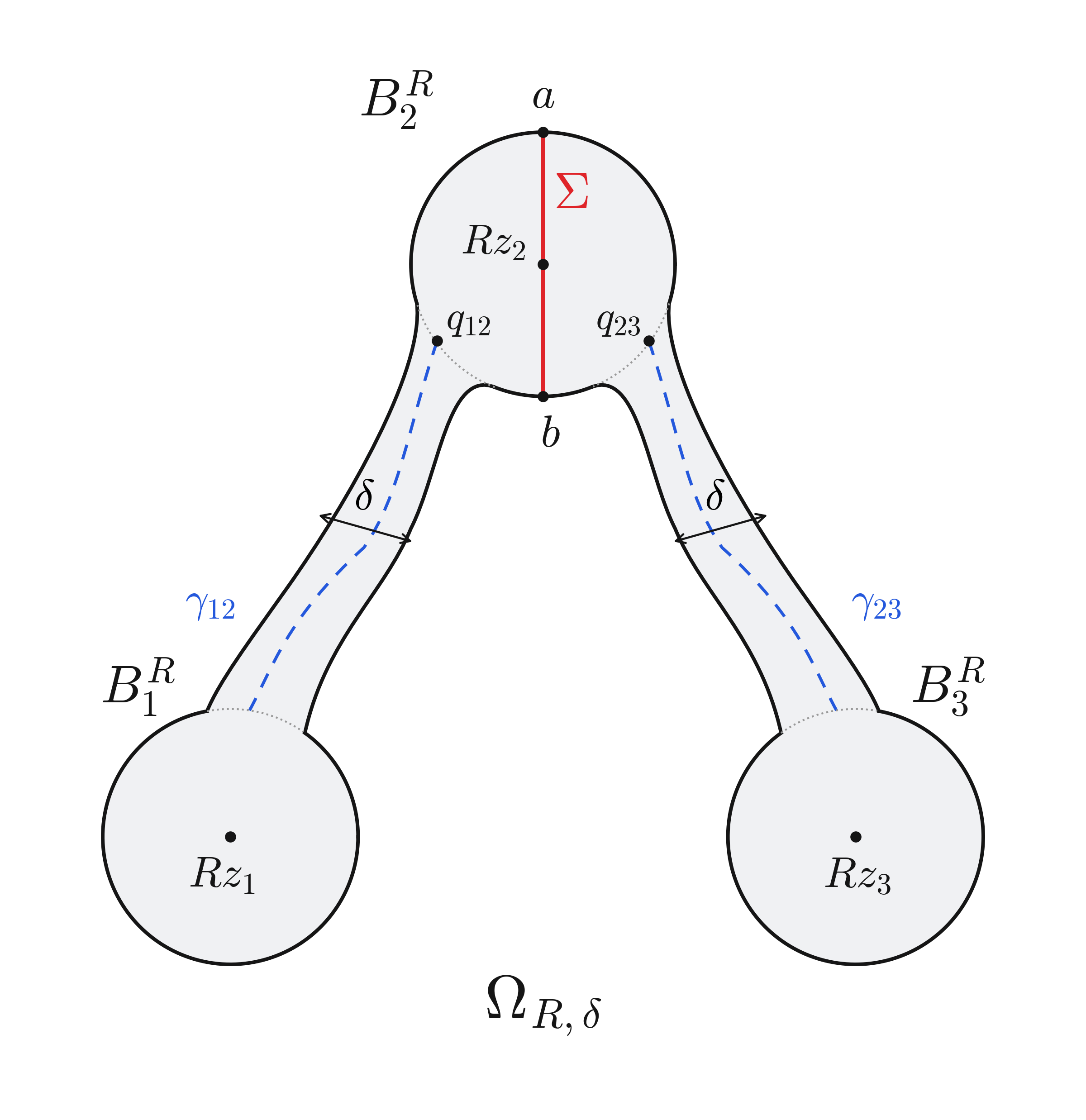}
		\caption{Construction of the smooth, simply connected
			domain $\Om_{R,\delta}$ by joining the three disks
			$B_1^R$, $B_2^R$ and $B_3^R$ through two thin tubes
			of width $\delta$, obtained by thickening the curves
			$\gamma_{12}$ and $\gamma_{23}$.
			The crosscut $\Sigma=[a,b]\subset\overline{B_2^R}$
			separates the two tube entrances, so that every path
			connecting $B_1^R$ to $B_3^R$ inside $\Om_{R,\delta}$
			must intersect $\Sigma$.}
		\label{fig:disksconnected}
	\end{figure}

	We now construct such a separating curve.
	Choose two distinct points
	$$
	a,b\in\p B_2^R\setminus\{q_{12},q_{23}\}
	$$
	such that $q_{12}$ and $q_{23}$ belong to different connected
	components of
	$$
	\p B_2^R\setminus\{a,b\} .
	$$
	We further require that $a$ and $b$ lie at a positive distance
	from the fixed connecting curves. Define the crosscut
	$$
	\Sigma\coloneq[a,b]
	=\{(1-t)a+tb:0\leq t\leq1\} .
	$$
	Since $B_2^R$ is a disk, the open segment joining $a$ and $b$
	is entirely contained in $B_2^R$. Therefore,
	$$
	\Sigma\setminus\{a,b\}\subset B_2^R,
	\qquad
	\Sigma\cap\p B_2^R=\{a,b\} .
	$$
	Note that every continuous path contained in $\Om_{R,\delta}$ joining $B_1^R$ to $B_3^R$ must intersect $\Sigma$ (see \Cref{fig:disksconnected}). Consequently, $B_1^R$ and $B_3^R$ belong to different connected components of $\Om_{R,\delta}\setminus\Sigma$.
	
\begin{figure}[t]
		\includegraphics[width=0.55\linewidth]{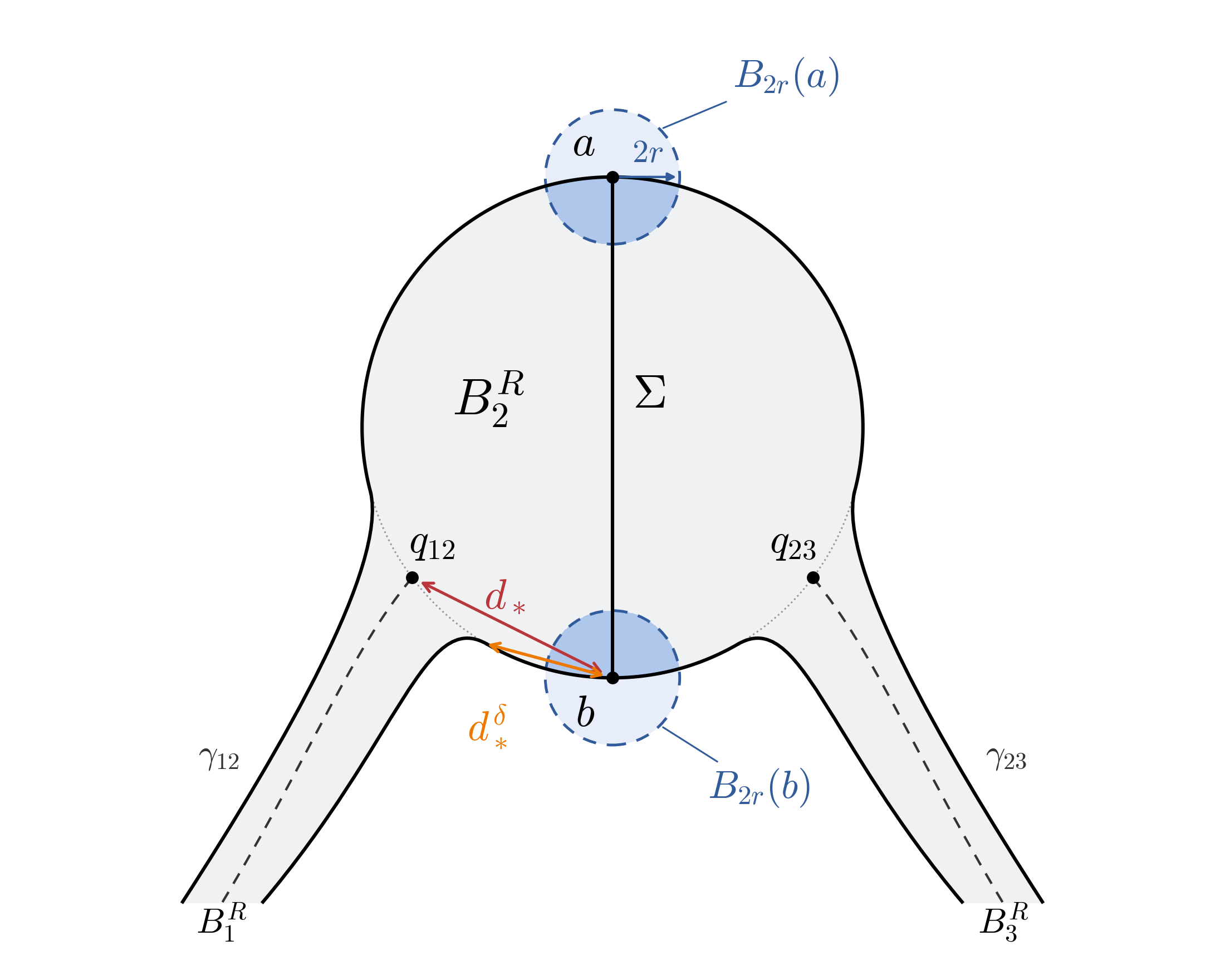}
		\caption{Uniform local geometry near the endpoints
			$a,b$ of the separating crosscut $\Sigma$.
			The endpoints lie at a fixed positive distance
			from the connecting curves and the outer disks.
			Consequently, there exist $r>0$ and $\delta_0>0$,
			independent of the tube width $\delta$, such that
			$\Om_{R,\delta}\cap B_{2r}(e)
			=B_2^R\cap B_{2r}(e)$
			for every $e\in\{a,b\}$ and
			$0<\delta<\delta_0$.}
		\label{fig:geometrialocaleb2}
	\end{figure}

	It remains to verify a geometric property (see \Cref{fig:geometrialocaleb2}) that will be
	essential for establishing the strict negativity of
	$u_{R,\delta}$ along $\Sigma\setminus\{a,b\}$, particularly near its endpoints.
	Since the endpoints $a$ and $b$ are fixed independently
	of $\delta$ and lie away from the connecting curves, we
	can choose $r>0$ and $\delta_0>0$ such that
	\begin{equation}\label{localgeometry}
		\Om_{R,\delta}\cap B_{2r}(e)=B_2^R\cap B_{2r}(e) ,
		\quad
		e\in\{a,b\} ,
		\quad 0<\delta<\delta_0 .
	\end{equation}
	More precisely, set
	$$
	E\coloneq\{a,b\}
	$$
	and consider the compact set
	$$
	\mathcal{K}\coloneq
	\overline{B_1^R}\cup\overline{B_3^R}
	\cup\gamma_{12}\cup\gamma_{23} .
	$$
	By construction, $E\cap \mathcal{K}=\emptyset$, and hence
	$$
	d_*\coloneq\operatorname{dist}(E, \mathcal{K})>0 .
	$$
	By \ref{P3}, there exists a constant $C>0$, independent of $\delta$, such that
	\begin{equation}\label{costr1}
		\Om_{R,\delta}\setminus B_2^R\subset\left\{x\in\R^2:\dist(x, \mathcal{K})<C\delta\right\} .
	\end{equation}
	Choose $\delta_0>0$ sufficiently small that
	\begin{equation}\label{costr2}
		C\delta_0<\frac{d_*}{2} .
	\end{equation}
	Then, fix $0<\delta<\delta_0$ and $x \in \Omrd \setminus B_2^R$. From \eqref{costr1} and \eqref{costr2}, we have 
	$$\dist(x,E)\geq d_*-\dist(x,\mathcal{K})>\frac{d_*}{2}  .$$
	It follows that
	$$
	\dist\bigl(E,\Om_{R,\delta}\setminus B_2^R\bigr)
	\geq\frac{d_*}{2} , \qquad \forall 0<\delta<\delta_0  .
	$$
	We may therefore choose
	$$
	r\coloneq\frac{d_*}{8}>0 ,
	$$
	which is independent of $\delta$. In particular, for
	every $e\in\{a,b\}$ and every $0<\delta<\delta_0$, we have
	$$
	B_{2r}(e)\cap
	\bigl(\Om_{R,\delta}\setminus B_2^R\bigr)
	=\emptyset .
	$$
	Recalling that $B_2^R\subset\Om_{R,\delta}$, \eqref{localgeometry} follows.
	\subsection{Proof of \Cref{main3}}\label{Proofofmain3}
	\begin{proof}[Proof of \Cref{main3}] 
		For simplicity, we divide the proof into two steps.\medskip\\
		\textbf{Step 1:} Spectral convergence as $\delta\to0$.\medskip\\
		Fix $R$ so large that \Cref{main3disconnected} applies and $CR^{-p}\leq\varepsilon_0c_0/2$, where $C$ is the constant in \eqref{strictnegativity}. Hence, \eqref{strictnegativity} gives
		\begin{equation}\label{ur0quotientB2}
			\frac{u_R^0}{d_2^s}\leq -\frac{\eps_0 c_0}{2} \quad \text{in } \overline{B_2^R}.
		\end{equation} 
		Let $u_{R,\delta}$ be a real-valued, $L^2$-normalized eigenfunction of $L_{\Omrd}$ associated with the second eigenvalue $\lambda_2(\Omrd)$. We choose its sign so that
		\begin{equation}\label{choicesignudelta}
			\scal{u_{R,\delta},u_R^0}_{L^2(\R^2)}\geq 0  .
		\end{equation}
		We prove that, for every fixed $k\geq1$,
		\begin{equation}\label{conveigenvalues}
			\lambda_k(\Omrd)\to\lambda_k(\Omrz) \quad \text{as } \delta\to0  ,
		\end{equation}
		and 
		\begin{equation}\label{conveigenfunctions}
			u_{R,\delta}\to u_R^0 \quad \text{in } L^2(\R^2) \quad \text{as } \delta\to0  .
		\end{equation}
		
		We first establish \eqref{conveigenvalues}. By construction,
		$$\Omrz\subset\Omrd  ,$$
		and consequently,
		$$\tilde H_0^s(\Omrz)\subset\tilde H_0^s(\Omrd)  .$$
		Therefore, by the min-max principle \eqref{minmaxcourant}, we obtain
		\begin{equation}\label{eigOmrdleqeigOmR0}
			\lambda_k(\Omrd)\leq\lambda_k(\Omrz) \qquad \forall k\geq1  .
		\end{equation}
		
		Now, suppose that \eqref{conveigenvalues} does not hold. Since \eqref{eigOmrdleqeigOmR0} holds for every $\delta>0$, there exist $\eps>0$ and a sequence $\delta_j\searrow0$ such that
		\begin{equation}\label{contradiction}
			\lambda_k(\Om_{R,\delta_j})\leq\lambda_k(\Omrz)-\eps
			\qquad \forall j\geq 1  .
		\end{equation}
		For each $j$, let $\{u_{1,j},\ldots,u_{k,j}\}$ be an $L^2$-orthonormal family of eigenfunctions associated with the first $k$ eigenvalues of $L_{\Om_{R,\delta_j}}$, counted with multiplicity.\\
		Hence, we have
		$$\norm{u_{i,j}}_{L^2(\R^2)}^2+\E_s(u_{i,j},u_{i,j})
		=1+\lambda_i(\Om_{R,\delta_j}) \qquad \forall i \in \{1,\dots,k\}, \forall j\geq 1  .$$
		Using \eqref{eigOmrdleqeigOmR0} and the ordering of the eigenvalues, we obtain
		$$1+\lambda_i(\Om_{R,\delta_j})
		\leq1+\lambda_k(\Omrz) \qquad \forall i=1,\ldots,k  .$$
		Hence, for each fixed $i\in\{1,\ldots,k\}$, the sequence $\{u_{i,j}\}_j$ is uniformly bounded in $H^s(\R^2)$. Therefore, by weak compactness, there exists $v_i\in H^s(\R^2)$ such that, up to a subsequence,
		\begin{equation}\label{uijviweak}
			u_{i,j}\rightharpoonup v_i \quad \text{in } H^s(\R^2)  .
		\end{equation}
		Since $k$ is fixed, we may choose a common subsequence for which this convergence holds for every $i=1,\ldots,k$.\\
		By \ref{P1}, the domains $\Om_{R,\delta_j}$ are contained in a fixed bounded ball $B_*$ for all sufficiently large $j$. Since the embedding
		$H^s(B_*)\hookrightarrow\hookrightarrow L^2(B_*)$
		is compact, we obtain, up to a further subsequence,
		$$u_{i,j}\to v_i \quad \text{in } L^2(B_*)  .$$
		Moreover, each $u_{i,j}$ vanishes almost everywhere outside $B_*$. Consequently,
		\begin{equation}\label{uijviL2}
			u_{i,j}\to v_i \quad \text{in } L^2(\R^2)  .
		\end{equation}
		
		We next show that each limit function $v_i$ belongs to $\tilde H_0^s(\Omrz)$.\\
		Set
		$$E_j\coloneq\Om_{R,\delta_j}\setminus\Omrz  .$$
		By \ref{P2},
		\begin{equation}\label{measEj}
			|E_j|\to0 \quad \text{as } j\to+\infty  .
		\end{equation}
		Since $u_{i,j}$ vanishes almost everywhere in $\R^2\setminus\Om_{R,\delta_j}$, we have
		\begin{align*}
			\norm{v_i}_{L^2(\R^2\setminus\Omrz)}
			&\leq\norm{v_i-u_{i,j}}_{L^2(\R^2\setminus\Omrz)}
			+\norm{u_{i,j}}_{L^2(\R^2\setminus\Omrz)}\\
			&\leq\norm{v_i-u_{i,j}}_{L^2(\R^2)}
			+\norm{u_{i,j}}_{L^2(E_j)}\\
			&\leq2\norm{v_i-u_{i,j}}_{L^2(\R^2)}
			+\norm{v_i}_{L^2(E_j)}  .
		\end{align*}
		The first term on the right-hand side tends to zero by \eqref{uijviL2}. Moreover, by \eqref{measEj} and the absolute continuity of the Lebesgue integral,
		$$\norm{v_i}_{L^2(E_j)}\to0 \quad \text{as } j\to+\infty  .$$
		Therefore,
		$$\norm{v_i}_{L^2(\R^2\setminus\Omrz)}=0  ,$$
		which implies
		$$v_i=0 \quad \text{a.e. in } \R^2\setminus\Omrz  .$$
		Since $v_i\in H^s(\R^2)$ and $\Omrz$ is a finite union of disks with pairwise disjoint closures, hence a Lipschitz open set, the characterization \eqref{characterizationH0s} yields
		$$v_i\in\tilde H_0^s(\Omrz)  .$$
		
		We now show that the limit functions $v_1,\ldots,v_k$ are orthonormal. From \eqref{uijviL2}, we have
		$$\scal{u_{i,j},u_{\ell,j}}_{L^2(\R^2)}
		\to\scal{v_i,v_\ell}_{L^2(\R^2)}
		\quad \text{as } j\to+\infty  .$$
		Recalling that the functions $u_{1,j},\ldots,u_{k,j}$ are orthonormal, we obtain
		$$\scal{v_i,v_\ell}_{L^2(\R^2)}=\delta_{i\ell}
		\qquad \forall i,\ell\in\{1,\ldots,k\}  .$$
		In particular,
		\begin{equation*}
			\norm{v_i}_{L^2(\R^2)}=1 \qquad \forall i=1,\ldots,k  .
		\end{equation*}
		Thus, $\{v_1,\ldots,v_k\}$ is an orthonormal family and, in particular, its elements are linearly independent.
		
		Consider now the $k$-dimensional subspace
		$$V\coloneq\spann\{v_1,\ldots,v_k\}\subset\tilde H_0^s(\Omrz)  .$$
		For any $v\in V$, write
		$$v=\sum_{i=1}^k c_iv_i \quad \text{and} \quad \tilde v_j\coloneq\sum_{i=1}^k c_iu_{i,j} .$$
		By \eqref{uijviweak}, we have
		$$\tilde v_j\rightharpoonup v \quad \text{in } H^s(\R^2)  .$$
		Hence, by the weak lower semicontinuity of the fractional Dirichlet energy,
		$$\E_s(v,v)\leq\liminf_{j\to+\infty}\E_s(\tilde v_j,\tilde v_j)  .$$
		Since $u_{1,j},\ldots,u_{k,j}$ are orthonormal eigenfunctions, we have
		\begin{align*}
			\E_s(\tilde v_j,\tilde v_j)
			&=\sum_{i=1}^k|c_i|^2\lambda_i(\Om_{R,\delta_j})\\
			&\leq\lambda_k(\Om_{R,\delta_j})\sum_{i=1}^k|c_i|^2  .
		\end{align*}
		Consequently,
		$$\E_s(v,v)\leq
		\left(\liminf_{j\to+\infty}\lambda_k(\Om_{R,\delta_j})\right)
		\norm{v}_{L^2(\R^2)}^2 .$$
		Therefore, we have 
		$$\frac{\E_s(v,v)}{\norm{v}_{L^2(\R^2)}^2}
		\leq\liminf_{j\to+\infty}\lambda_k(\Om_{R,\delta_j})
		\qquad \forall v\in V\setminus\{0\}  .$$
		Applying the min-max principle \eqref{minmaxcourant} to the subspace $V$, we obtain
		$$\lambda_k(\Omrz)
		\leq\liminf_{j\to+\infty}\lambda_k(\Om_{R,\delta_j})  .$$
		On the other hand, from \eqref{contradiction} we have that
		$$\liminf_{j\to+\infty}\lambda_k(\Om_{R,\delta_j})
		\leq\lambda_k(\Omrz)-\eps  .$$
		Consequently,
		$$\lambda_k(\Omrz)\leq\lambda_k(\Omrz)-\eps  ,$$
		which is a contradiction. This proves \eqref{conveigenvalues}. Since $\lambda_1(\Omrz)<\lambda_2(\Omrz)<\lambda_3(\Omrz)$ by Step 4 of the proof of Theorem~\ref{main3disconnected}, applying \eqref{conveigenvalues} with $k=1,2,3$ shows that $\lambda_2(\Omrd)$ is simple for all sufficiently small $\delta$.\medskip\\
		
		We now establish the convergence of the second eigenfunctions in \eqref{conveigenfunctions}.\\
		Let $\{\delta_j\}_j$ be an arbitrary sequence converging to zero, and set
		$$u_j\coloneq u_{R,\delta_j}
		\quad \text{and} \quad
		\lambda_j\coloneq\lambda_2(\Om_{R,\delta_j})  .$$
		Arguing as above, the eigenvalue bound \eqref{eigOmrdleqeigOmR0} implies that $\{u_j\}_j$ is uniformly bounded in $H^s(\R^2)$. Therefore, up to a subsequence, there exists $v\in H^s(\R^2)$ such that
		\begin{equation}\label{ujvweak}
			u_j\rightharpoonup v \quad \text{in } H^s(\R^2)
		\end{equation}
		and
		\begin{equation}\label{ujvL2conv}
			u_j\to v \quad \text{in } L^2(\R^2)  .
		\end{equation}
		Moreover, we also have
		$$v\in\tilde H_0^s(\Omrz)
		\quad \text{and} \quad
		\norm{v}_{L^2(\R^2)}=1  .$$
		
		We show that $v$ is an eigenfunction of $L_R$ associated with $\lambda_2(\Omrz)$.\\
		Since $\Omrz\subset\Om_{R,\delta_j}$, the weak eigenvalue equation for $u_j$ gives
		$$\E_s(u_j,\pphi)=\lambda_j\int_{\R^2}u_j\pphi
		\qquad \forall\pphi\in C_c^\infty(\Omrz)  .$$
		Fix $\pphi\in C_c^\infty(\Omrz)$. Since $\E_s(\cdot,\pphi)$ is a continuous linear functional on $H^s(\R^2)$, \eqref{ujvweak} implies
		\begin{equation}\label{energyconv}
			\E_s(u_j,\pphi)\to\E_s(v,\pphi)  .
		\end{equation}
		On the other hand, from \eqref{ujvL2conv} and the eigenvalue convergence \eqref{conveigenvalues}, we have
		\begin{equation}\label{intujvconv}
			\lambda_j\int_{\R^2}u_j\pphi
			\to\lambda_2(\Omrz)\int_{\R^2}v\pphi  .
		\end{equation}
		Thus, combining \eqref{energyconv} and \eqref{intujvconv}, we obtain
		$$\E_s(v,\pphi)=\lambda_2(\Omrz)\int_{\R^2}v\pphi
		\qquad \forall\pphi\in C_c^\infty(\Omrz)  .$$
		By density, the same identity holds for every $\pphi\in\tilde H_0^s(\Omrz)$. Thus, $v$ is a normalized eigenfunction of $L_R$ associated with $\lambda_2(\Omrz)$.
		
		Recall that, for sufficiently large $R$, the eigenvalue $\lambda_2(\Omrz)$ is simple, as established in Step 4 of the proof of \Cref{main3disconnected}. Therefore, its eigenspace is one-dimensional. Hence, since both $v$ and $u_R^0$ are real-valued and normalized in $L^2(\R^2)$, we get
		$$v=\pm u_R^0  .$$
		However, from our choice of sign in \eqref{choicesignudelta}, it follows that
		$$\scal{u_j,u_R^0}_{L^2(\R^2)}\geq0
		\qquad \forall j\geq 1  .$$
		Passing to the limit and using \eqref{ujvL2conv}, we obtain
		$$\scal{v,u_R^0}_{L^2(\R^2)}\geq0  .$$
		Since $\norm{u_R^0}_{L^2(\R^2)}=1$, this excludes $v=-u_R^0$. Consequently,
		$$v=u_R^0  .$$
		
		We have therefore shown that every sequence $\delta_j\to0$ admits a subsequence along which
		$$u_{R,\delta_j}\to u_R^0 \quad \text{in } L^2(\R^2)  .$$
		It follows that the entire family $\{u_{R,\delta}\}_\delta$ must converge to $u_R^0$. This concludes the proof of \eqref{conveigenfunctions}.\medskip\\
		\textbf{Step 2:} Local uniform convergence and conclusion.\medskip\\
		For simplicity, set
		$$u_\delta\coloneq u_{R,\delta}
		\quad \text{and} \quad
		\lambda_\delta\coloneq\lambda_2(\Omrd)  .$$
		
		We first show that the $L^2$ convergence established in Step 1 implies uniform convergence on compact subsets of $\Omrz$.
		
		Let $K\subset\Omrz$ be compact, and choose an open set $U$ such that
		$$K\subset U\subset\overline U\subset\Omrz  .$$
		Since $u_\delta$ is an eigenfunction of $L_{\Omrd}$, it satisfies
		$$
		\begin{cases}
			(-\lap)^s u_\delta=\lambda_\delta u_\delta & \text{in } \Omrd  ,\\
			u_\delta=0 & \text{in } \R^2\setminus\Omrd  .
		\end{cases}
		$$
		Applying \cite[Remark 3.2]{BrascoParini} in dimension $2$, with integrability exponent $2$, we obtain
		$$
		\norm{u_\delta}_{L^\infty(\R^2)}
		\leq C_s\lambda_\delta^{1/(2s)}\norm{u_\delta}_{L^2(\Omrd)}\leq C_s ,
		$$
		where $C_s$ depends only on $s$. The last inequality holds since $\norm{u_\delta}_{L^2(\Omrd)}=1$ and the eigenvalues are uniformly bounded by \eqref{eigOmrdleqeigOmR0}.
		Consequently,
		\begin{equation}\label{supnormudelta}
			\sup_{\delta}\left(
			\norm{u_\delta}_{L^\infty(\R^2)}
			+\norm{\lambda_\delta u_\delta}_{L^\infty(\R^2)}
			\right)<+\infty  .
		\end{equation}
		We now derive a uniform interior Hölder bound. Fix $\rho>0$ such that $B_{4\rho}(z)\subset\Omrz$ for every $z\in\overline U$. For such $z$, the rescaled function $v(y)=u_\delta(z+4\rho y)$ satisfies
		$$
		(-\lap)^s v=(4\rho)^{2s}\lambda_\delta v \qquad\text{in } B_1 .
		$$
		By \eqref{supnormudelta}, both $\norm{v}_{L^\infty(\R^2)}$ and the supremum of the right-hand side in $B_1$ are bounded independently of $z$ and $\delta$.
		Then, \cite[Proposition 5]{ServadeiValdinoci} gives a bound for $v$ in $C^\beta(\overline{B_{1/4}})$, for some $\beta\in(0,\min\{2s,1\})$, that is uniform in $z$ and $\delta$. Scaling back, and recalling that $\rho$ is fixed, we obtain
		$$\sup_{\delta}\ \sup_{z\in\overline U}\ \norm{u_\delta}_{C^\beta(\overline{B_\rho(z)})}<+\infty .$$ This controls uniformly the Hölder quotient of $u_\delta$ for all $x,y\in\overline U$ with $|x-y|<\rho$. If $|x-y|\geq\rho$, then by \eqref{supnormudelta}
		$$
		\frac{|u_\delta(x)-u_\delta(y)|}{|x-y|^\beta}\leq\frac{2\norm{u_\delta}_{L^\infty(\mathbb R^2)}}{\rho^\beta}\leq C .
		$$ 
		Thus, we conclude that
		\begin{equation*}
			\sup_{\delta}
			\norm{u_\delta}_{C^\beta(\overline{U})}
			\leq C_{U}<+\infty  ,
		\end{equation*}
		for some $\beta\in(0,\min\{2s,1\})$, where $C_{U}>0$ is independent of $\delta$.\\
		In particular, the family $\{u_\delta\}_\delta$ is uniformly bounded and equicontinuous on $\overline{U}$. By the Arzelà--Ascoli theorem and \eqref{conveigenfunctions}, every sequence $\delta_j\searrow0$ admits a subsequence along which $u_{\delta_j}$ converges uniformly on $\overline U$ to a continuous function that coincides almost everywhere with $u_R^0$, and hence everywhere in $U$, since $u_R^0$ is continuous in $\Omrz$, as observed in \Cref{Introduction}. Hence, the entire family converges uniformly on $\overline{U}$. In particular,
		\begin{equation}\label{interioruniformconv}
			u_\delta\to u_R^0
			\quad \text{uniformly on every compact subset of } \Omrz  .
		\end{equation}
		
		We now use this convergence to study the nodal domains of $u_\delta$.\\
		By \Cref{main3disconnected}, we know that
		$$u_R^0>0 \quad \text{in } B_1^R\cup B_3^R$$
		and
		$$u_R^0<0 \quad \text{in } B_2^R  .$$
		In particular, for any fixed points
		$$x_i\in B_i^R  , \quad i=1,2,3  ,$$
		the convergence \eqref{interioruniformconv} implies that, for sufficiently small $\delta$,
		\begin{equation}\label{udeltapositiveB13}
			u_\delta(x_1)>0
			\quad \text{and} \quad
			u_\delta(x_3)>0  ,
		\end{equation}
		whereas
		\begin{equation}\label{udeltanegativeB2}
			u_\delta(x_2)<0  .
		\end{equation}
		
		Our next goal is to prove that
		\begin{equation}\label{udeltaSigmaOm}
			u_\delta<0 \quad \text{on } \Sigma\cap\Omrd
		\end{equation}
		for all sufficiently small $\delta$.\\
		The main difficulty is that $\Sigma$ meets $\p B_2^R$ at the points of $E$, where \eqref{interioruniformconv} does not directly apply. Since the constant in the global estimate \cite[Theorem 1.2]{RosOtonSerra2014} depends on the domain $\Omrd$, we instead exploit the fact that, by \eqref{localgeometry}, the geometry of $\Omrd$ near each endpoint of $\Sigma$ is independent of $\delta$, and apply a local boundary regularity estimate.\\
		More precisely, fix an endpoint $e\in E$. Let $r>0$ and $\delta_0>0$ be as in \eqref{localgeometry}. In particular, recall that both are independent of $\delta$. Hence, set
		$$A\coloneq\overline{B_2^R\cap B_r(e)}$$
		and
		$$d_2(x)\coloneq\dist(x,\R^2\setminus B_2^R)  .$$
		We have
		$$
		\begin{cases}
			(-\lap)^s u_\delta=\lambda_\delta u_\delta
			& \text{in }B_2^R\cap B_{2r}(e)  ,\\
			u_\delta=0
			& \text{in }B_{2r}(e)\setminus B_2^R  .
		\end{cases}
		$$
		By \eqref{localgeometry}, $\Omega_{R,\delta}\cap B_{2r}(e)=B_2^R\cap B_{2r}(e)$ for $0<\delta<\delta_0$. Hence $v_\delta(y):=u_\delta(e+2ry)$ satisfies
		$$(-\lap)^s v_\delta=(2r)^{2s}\lambda_\delta v_\delta\ \text{ in } D\cap B_1,\qquad v_\delta=0\ \text{ in } B_1\setminus D,$$
		where $D\coloneq(B_2^R-e)/(2r)$ is a fixed disk, independent of $\delta$. For each fixed $\delta$, $u_\delta$ is continuous by \cite[Proposition 1.1]{RosOtonSerra2014}, hence a viscosity solution by \cite[Remark 2.11]{RosOtonSerra2014}. Since the reference domain $D$ does not depend on $\delta$, the local boundary estimate \cite[Theorem 1.2]{RosOtonSerra2017}, applied in $D\cap B_1$ and scaled back using $d_2(e+2ry)=2r\operatorname{dist}(y,\partial D)$, gives
		\begin{equation}\label{localboundaryestimate}
			\norm*{\frac{u_\delta}{d_2^s}}_{C^\alpha(A)}
			\leq C\left(\norm{u_\delta}_{L^\infty(\R^2)}+\norm{\lambda_\delta u_\delta}_{L^\infty(B_2^R\cap B_{2r}(e))}\right)  ,
		\end{equation}
		for some $\alpha\in(0,s)$, where $C>0$ depends on $B_2^R$, $r$, $s$ and $\alpha$, but not on $\delta$. 
	
		Therefore, by \eqref{supnormudelta} and \eqref{localboundaryestimate}, we conclude that
		\begin{equation*}
			\sup_{0<\delta<\delta_0}
			\norm*{\frac{u_\delta}{d_2^s}
			}_{C^\alpha(A)}
			<+\infty  .
		\end{equation*}
		Consequently, the family $\{u_\delta/d_2^s\}_\delta$ is uniformly bounded and equicontinuous on the compact set $A$. By the Arzelà--Ascoli theorem, every sequence $\delta_j\searrow0$ admits a subsequence $\{\delta_{j_m}\}_m$ such that
		$$\frac{u_{\delta_{j_m}}}{d_2^s}\to g
		\quad \text{uniformly on } A  ,$$
		for some $g\in C(A)$.\\
		We now identify the limit $g$. Fix $x\in B_2^R\cap B_r(e)$. Since $d_2(x)>0$, the interior convergence \eqref{interioruniformconv} yields
		$$\frac{u_{\delta_{j_m}}(x)}{d_2^s(x)}
		\to\frac{u_R^0(x)}{d_2^s(x)}  .$$
		Therefore,
		$$g(x)=\frac{u_R^0(x)}{d_2^s(x)}
		\qquad \forall x\in B_2^R\cap B_r(e)  .$$
		Since both $g$ and $u_R^0/d_2^s$ extend continuously to $A$, they coincide on the whole of $A$.\\
		Finally, as the original sequence $\{\delta_j\}_j$ was arbitrary, it follows that
		\begin{equation*}
			\frac{u_\delta}{d_2^s}\to\frac{u_R^0}{d_2^s}
			\quad \text{uniformly on } A
			\quad \text{as } \delta\to0  .
		\end{equation*}
		
		Hence, by our choice of $R$, \eqref{ur0quotientB2} gives, for sufficiently small $\delta$,
		$$
		\frac{u_\delta(x)}{d_2^s(x)}
		\leq -\frac{\eps_0 c_0}{4}
		\qquad \forall x\in A  .
		$$
		Since $d_2(x)>0$ in $B_2^R$, we conclude that
		\begin{equation}\label{udeltaendpoints}
			u_\delta(x)<0
			\qquad \forall x\in B_2^R\cap B_r(e)  .
		\end{equation}
		Since $E$ is finite, \eqref{udeltaendpoints} holds
		simultaneously for all $e\in E$ for sufficiently
		small $\delta$.
	
		We now consider the remaining portion of $\Sigma$. Define
		$$
		\Sigma'\coloneq
		\Sigma\setminus\bigcup_{e\in E}B_r(e)  .
		$$
		By construction, $\Sigma'$ is a compact subset of $B_2^R$. Since $u_R^0$ is continuous and strictly negative on $B_2^R$, we have
		$$m_{\Sigma'}\coloneq\max_{x\in\Sigma'}u_R^0(x)<0  .$$
		Therefore, by \eqref{interioruniformconv}, for sufficiently small $\delta$,
		\begin{equation}\label{udeltaK}
			u_\delta(x)\leq\frac{m_{\Sigma'}}{2}<0
			\qquad \forall x\in \Sigma'  .
		\end{equation}
		
		Combining \eqref{udeltaendpoints} and \eqref{udeltaK}, we conclude that
		$$u_\delta<0 \quad \text{on } \Sigma\cap\Omrd$$
		for all sufficiently small $\delta$. This proves \eqref{udeltaSigmaOm}.\medskip\\
		
		Finally, we show that $u_\delta$ has at least three nodal domains.\\
		Suppose by contradiction that $x_1$ and $x_3$ belong to the same positive nodal domain of $u_\delta$. Since this domain is open and connected, it contains a continuous path from $x_1$ to $x_3$, which must intersect $\Sigma\cap\Omrd$. This contradicts \eqref{udeltaSigmaOm}. Hence, by \eqref{udeltapositiveB13}, $x_1$ and $x_3$ belong to two distinct positive nodal domains of $u_\delta$, while \eqref{udeltanegativeB2} provides at least one negative nodal domain.
		
		Consequently,
		$$\N(u_\delta)\geq3$$
		for all sufficiently small $\delta$. Since $\Omrd$ is a smooth, bounded, simply connected domain by \ref{P1}, and $\lambda_2(\Omrd)$ is simple for all sufficiently small $\delta$ by Step 1, this concludes the proof.
	\end{proof}
	\section{The case of arbitrarily many nodal domains}\label{arbitrary_nodal_domains}
	The proof of \Cref{main} follows the same strategy as in the case $N=3$. We first construct a disconnected domain consisting of $N$ disjoint disks: $m:=N-1$ leaves, on which the second eigenfunction will be positive, and one hub, on which it will be negative. We then connect the disks by thin tubes and show that, for sufficiently small tube widths, the second eigenfunction has at least $N$ ordinary nodal domains.
	\subsection{Construction of the domain and notation}
	In the case $N=3$, we considered three disks $\{B_i^R\}_{i=1}^3$ of equal unit radius,
	whose relative positions ensured that the interaction matrix had a simple second eigenvalue with an eigenvector exhibiting the desired sign pattern $(+,-,+)$.
	For arbitrary $N$, this choice does not necessarily yield
	the desired spectral properties. To overcome this difficulty, we introduce an additional degree of freedom by allowing the radius of the hub disk to vary, while keeping the remaining disks of unit radius.\\
	The construction involves three parameters, $T$, $R$ and $\delta$, which will be chosen successively, and the order of the choices matters. We first choose and fix $T$ sufficiently large to ensure the desired spectral properties of the leading-order interaction matrix $M_T$. With $T$ fixed, we then choose $R$ sufficiently large to transfer these properties to the restricted fractional
	Dirichlet Laplacian on the disconnected domain.
	Finally, with both $T$ and $R$ fixed, we choose $\delta$
	sufficiently small to preserve the simplicity of the second
	eigenvalue and the desired nodal structure when connecting
	the disks by thin tubes.
	
	For simplicity and to facilitate comparison with the proof of the case $N=3$, we retain, whenever possible, the notation introduced in \Cref{Discconecteddomain}, adapting it to the present configuration.
	
	\begin{figure}[t]
		\includegraphics[width=0.6\linewidth]{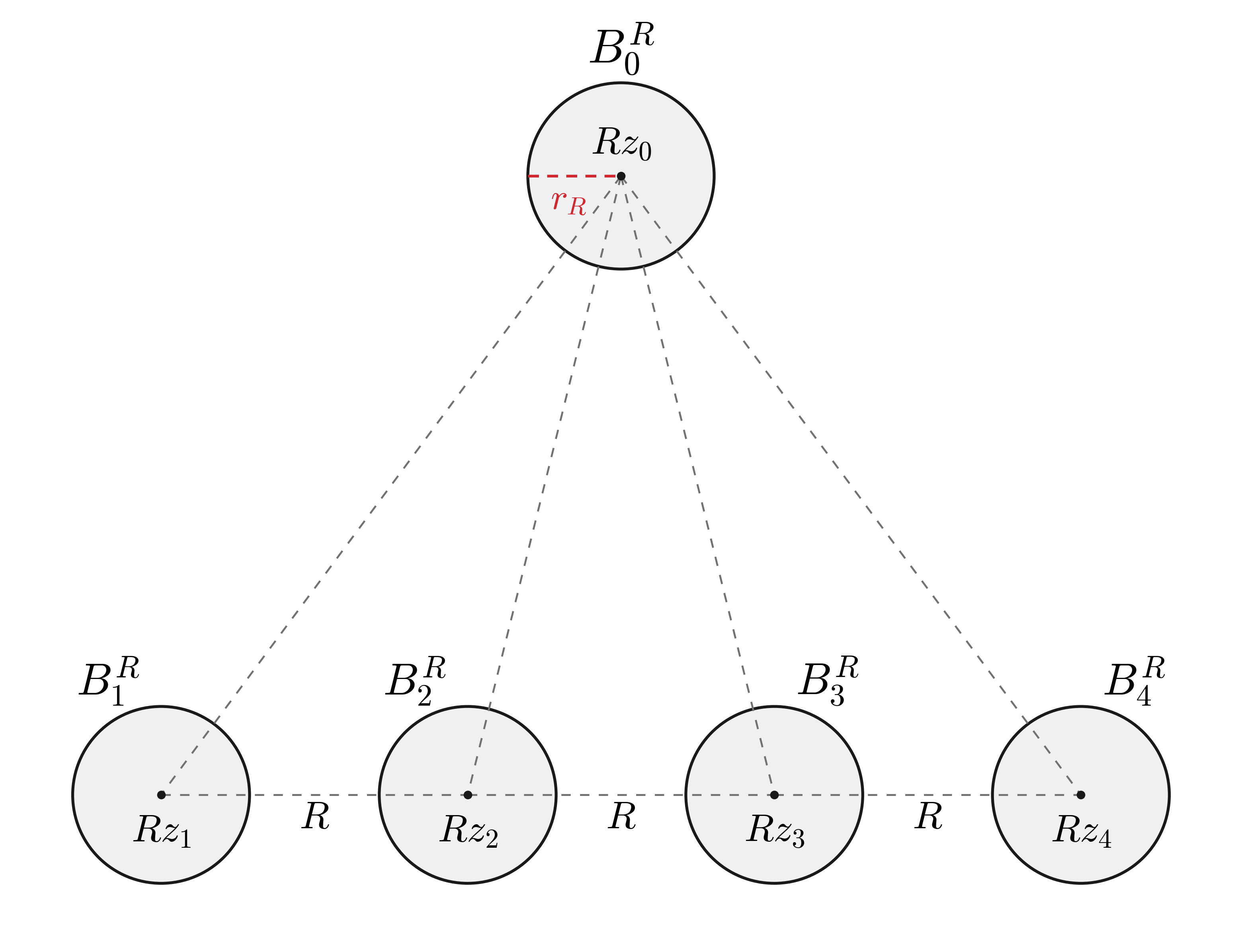}
		\caption{Schematic configuration of the disconnected domain $\Omega_R^0$ for $m=4$. For simplicity of representation only, the hub is shown centered
			above the leaves, rather than at the position prescribed by the construction.}
		\label{fig:disksn}
	\end{figure} 
	
	More precisely (see \Cref{fig:disksn}), let
	$$z_i=(i,0), \quad i=1,\dots,m,\qquad z_0=(0,T)  ,$$
	where $T>0$ is a parameter to be chosen sufficiently large. For $R>0$, define
	$$B_i^R:=B_1(Rz_i), \quad i=1,\dots,m,\qquad B_0^R:=B_{r_R}(Rz_0)  ,$$
	where the radius $r_R>0$ will be determined in Step 1 of the proof of \Cref{main}. In particular, we will choose $r_R$ so that
	$$r_R=1+O(R^{-p})  ,$$
	as established in \eqref{rRO} below.
	
	For convenience, set $r_i:=1$ for $i=1,\dots,m$ and $r_0:=r_R$. Since
	$$|z_i-z_j|\geq 1\qquad\forall i,j\in\{0,\dots,m\}, \quad i\neq j,$$
	provided that $T$ is sufficiently large, we have
	\begin{equation}\label{distxyN}
		|x-y|\geq R-r_i-r_j
		\qquad
		\forall x\in B_i^R,\ y\in B_j^R,\quad i\neq j  .
	\end{equation}
	In particular, the disks are pairwise disjoint for sufficiently large $R$, and their mutual distances tend to infinity as $R\to+\infty$.
	
	Moreover,
	\begin{equation}\label{areaN}
		|B_i^R|=\pi \quad i=1,\dots,m
		\quad \text{and} \quad |B_0^R|=\pi r_R^2  .
	\end{equation}
	
	Let $B=B_1(0)$ and recall that $\phi$ denotes the positive, $L^2$-normalized first eigenfunction of $L_B$, with corresponding eigenvalue $\lambda_B=\lambda_1(B)$.
	For each leaf, we introduce the translated ground state
	$$
	\phi_i^R(x):=\phi(x-Rz_i) ,\qquad i=1,\dots,m  ,
	$$
	extended by zero outside $B_i^R$.
	For the hub, we instead define
	$$
	\phi_0^R(x)\coloneq
	r_R^{-1}\phi\left(\frac{x-Rz_0}{r_R}\right)  ,
	$$
	extended by zero outside $B_0^R$.\\
	Note that
	\begin{equation*}
		\norm{\phi_i^R}_{L^2(B_i^R)}=1 \qquad \forall i=0,\dots,m  .
	\end{equation*}
	Moreover, by translation invariance, we have
	\begin{equation}\label{phiiReigenfN}
		L_{B_i^R}\phi_i^R=\lambda_B\phi_i^R  ,\qquad i=1,\dots,m  ,
	\end{equation}
	and
	$$
	\lambda_k(B_i^R)=\lambda_k(B)
	\qquad\forall k\geq1,\quad i=1,\dots,m  .
	$$
	On the other hand, the scaling property of the restricted fractional Dirichlet Laplacian gives
	\begin{equation}\label{phi0ReigenfN}
		L_{B_0^R}\phi_0^R=r_R^{-2s}\lambda_B\phi_0^R
	\end{equation}
	and
	\begin{equation}\label{eigenvBr0}
		\lambda_k(B_0^R)=r_R^{-2s}\lambda_k(B)
		\qquad \forall k\geq1  .
	\end{equation}
	
	We now define the disconnected domain
	$$
	\Omrz:=\bigcup_{i=0}^m B_i^R
	$$
	and the $(m+1)$-dimensional subspace
	$$
	V_R:=\spann\{\phi_1^R,\dots,\phi_m^R,\phi_0^R\}  .
	$$
	
	As in \Cref{Discconecteddomain}, we identify $L^2(\Omrz)$ with the Hilbert space
	$$
	\Hm:=\bigoplus_{i=0}^m L^2(B_i^R)  .
	$$
	Under this identification, the restricted fractional Dirichlet Laplacian $\Lm_R$ on $\Omrz$ admits the decomposition
	$$
	\Lm_R=L_R^0+W_R  ,
	$$
	where
	$$
	L_R^0\coloneq\bigoplus_{i=0}^m L_{B_i^R}
	$$
	and
	$$
	(W_Ru)_i(x)\coloneq
	-C_{2,s}\sum_{\substack{j=0\\j\neq i}}^m
	\int_{B_j^R}\frac{u_j(y)}{|x-y|^p}\,dy,
	\qquad x\in B_i^R  ,
	$$
	with $p=2+2s$.
	\begin{figure}[t!]
		\includegraphics[width=0.6\linewidth]{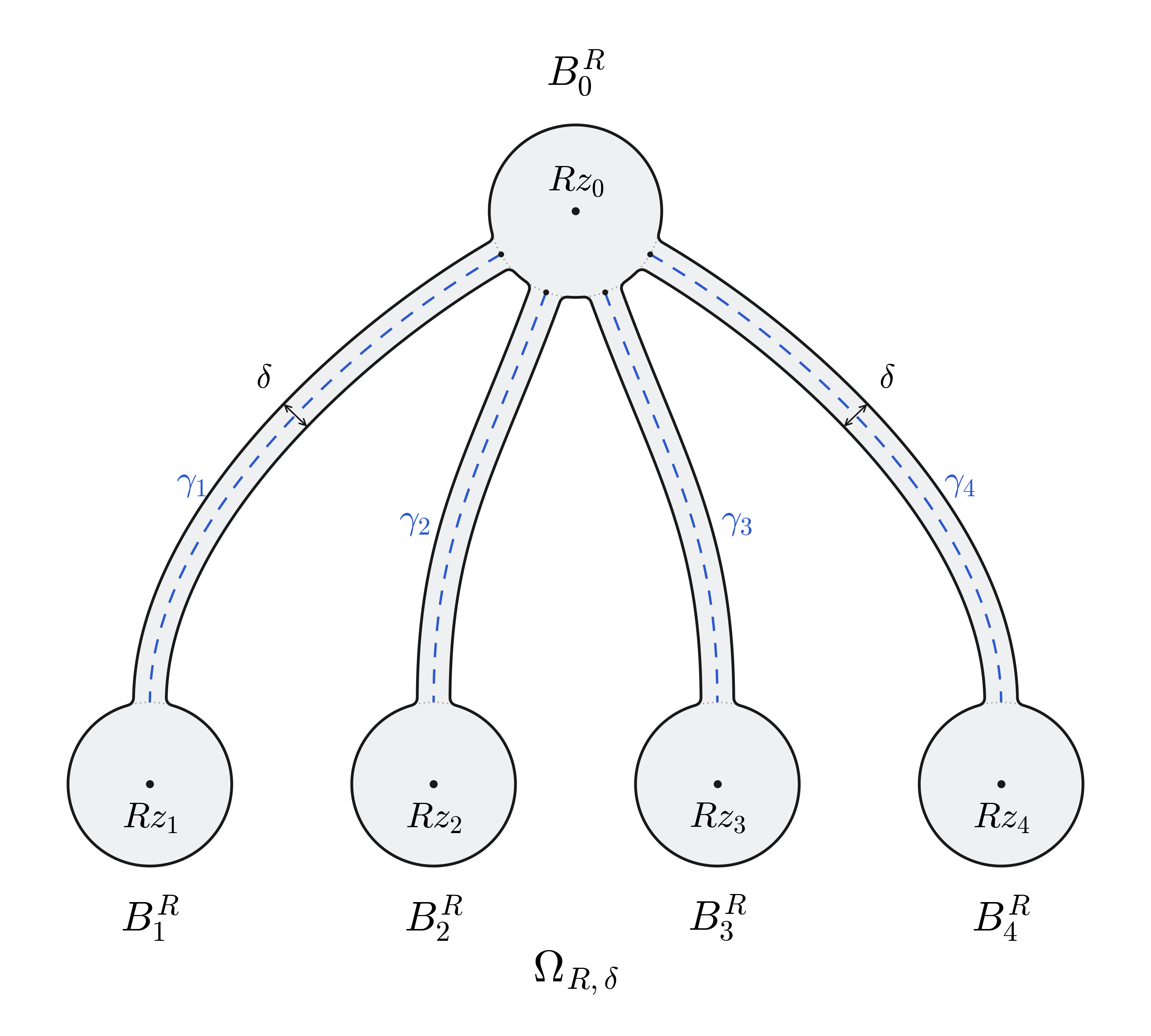}
		\caption{The connected domain $\Omega_{R,\delta}$ for $m=4$, obtained by joining each leaf disk to the hub through a thin tube of width $\delta$ along the curve $\gamma_i$. For simplicity of representation only, the hub is shown centered above the leaves, rather than at the position prescribed by the construction.}
		\label{fig:disksconnectedn}
	\end{figure}
	
	Finally, every $v\in V_R$ can be written as
	$$
	v=\sum_{i=1}^m d_i\phi_i^R+d_0\phi_0^R
	$$
	for suitable coefficients $d_i\in\R$, $i=0,\dots,m$. From \eqref{phiiReigenfN} and \eqref{phi0ReigenfN}, we obtain
	$$
	L_R^0v
	=\lambda_Bv+
	\lambda_B(r_R^{-2s}-1)d_0\phi_0^R  .
	$$
	In particular, for every $v\in V_R$ and $w\in \D(L_R^0)\cap V_R^\bot$, we have
	\begin{equation*}
		\scal{L_R^0v,w}_\Hm=0  .
	\end{equation*}
	Moreover, by the self-adjointness of $L_R^0$,
	$$
	\scal{v,L_R^0w}_\Hm=0  .
	$$
	
	We now connect the $m$ leaves to the hub by $m$ sufficiently thin tubes, following the construction described in the case $N=3$ (see \Cref{fig:disksconnectedn} for an illustration with $m=4$).
	
	More precisely, for each $i=1,\dots,m$, we choose a smooth simple curve $\gamma_i$ joining $B_i^R$ to $B_0^R$, such that the curves are pairwise disjoint and each curve meets only the two disks it connects, at its endpoints. We also require that the curves meet $\p B_0^R$ at $m$ distinct points
	$$
	q_1,\dots,q_m\in\p B_0^R  .
	$$
	By thickening these curves into smooth tubes of width $\delta>0$ as in Section~\ref{Discconectedtoconn}, so that the analogues of \ref{P1}--\ref{P3} hold, we obtain, for sufficiently small $\delta$, a bounded, smooth, simply connected domain $\Om_{R,\delta}$ satisfying
	$$
	\Omrz\subset\Om_{R,\delta}  ,
	$$
	where the tubes provide the only connections between the disks.
	
\begin{figure}[t]
		\includegraphics[width=0.55\linewidth]{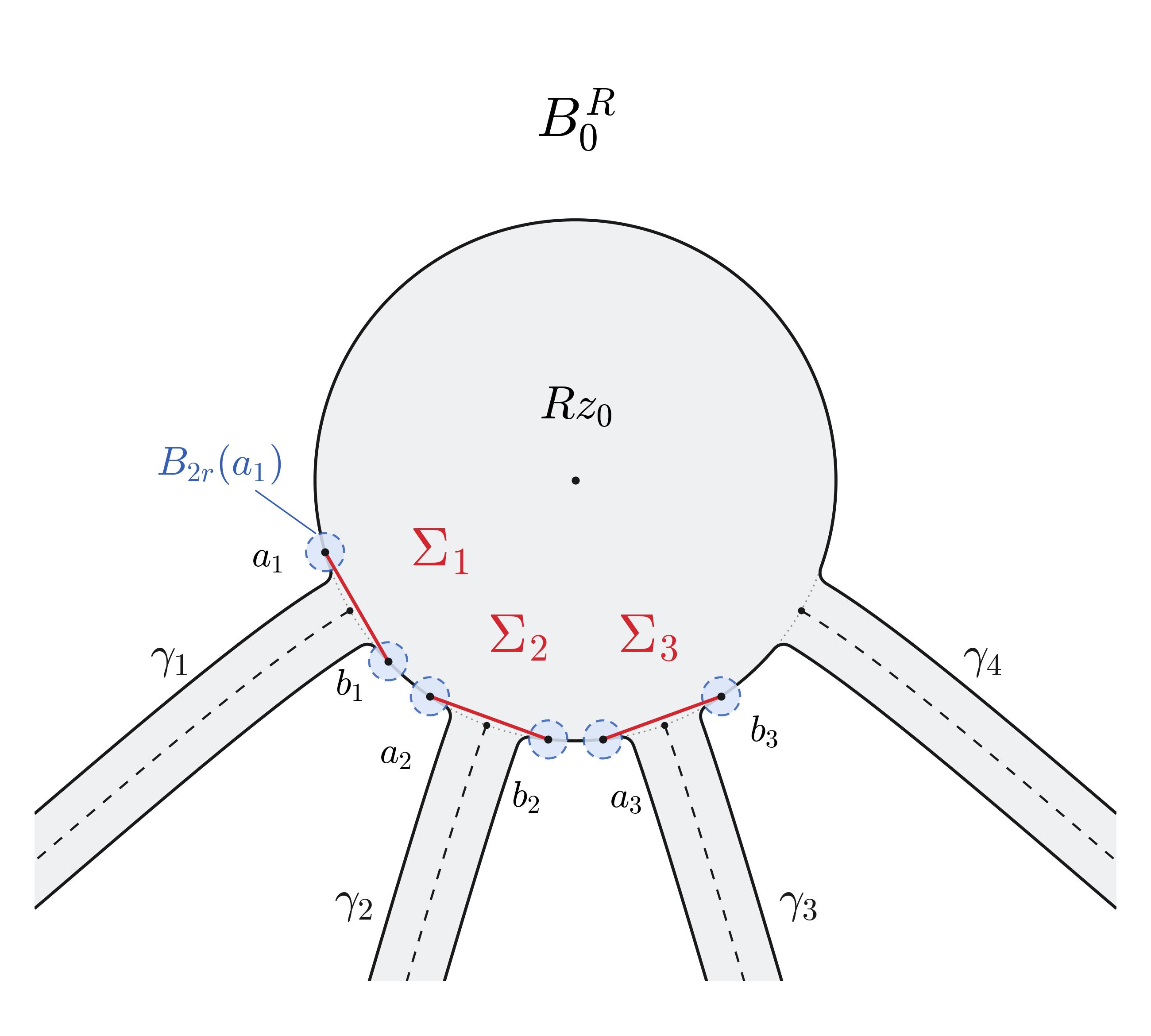}
		\caption{Separating crosscuts and local geometry near the hub.}
		\label{fig:geometrialocalehub}
	\end{figure}

	As in the case $N=3$, we introduce separating crosscuts inside the hub (see \Cref{fig:geometrialocalehub}). For each $i=1,\dots,m-1$, choose two distinct points
	$$
	a_i,b_i\in\p B_0^R
	$$
	such that one of the two boundary arcs joining $a_i$ to $b_i$ contains $q_i$ but no other tube entrance. We choose these arcs pairwise disjoint and sufficiently small so that their endpoints lie at a positive distance from all the connecting curves.
	
	Define
	$$
	\Sigma_i\coloneq[a_i,b_i] ,\qquad i=1,\dots,m-1  .
	$$

	The crosscuts can be chosen pairwise disjoint, and their union
	$$
	\Sigma\coloneq\bigcup_{i=1}^{m-1}\Sigma_i
	$$
	separates the hub into $m$ connected components, each containing precisely one tube entrance on its boundary.
	
	Since the tubes provide the only connections between the disks, every continuous path in $\Om_{R,\delta}$ joining two distinct leaves must intersect $\Sigma$, for sufficiently small $\delta$.
	
	Finally, we denote by
	$$
	E\coloneq\bigcup_{i=1}^{m-1}\{a_i,b_i\}
	$$
	the set of endpoints of the crosscuts, and define the
	compact set
	$$
	\mathcal{K}\coloneq
	\bigcup_{j=1}^m\overline{B_j^R}
	\cup
	\bigcup_{j=1}^m\gamma_j.
	$$
	Since, by construction, $E\cap \mathcal{K}=\emptyset$, we have
	$$
	\dist(E,\mathcal{K})>0.
	$$
	Arguing as in \Cref{Discconectedtoconn}, we can therefore
	choose $r>0$ and $\delta_0>0$ sufficiently small so that
	\begin{equation}\label{localgeometryN}
	\Om_{R,\delta}\cap B_{2r}(e)
	=
	B_0^R\cap B_{2r}(e)
	\qquad
	\forall e\in E,\quad \forall\delta\in(0,\delta_0).
	\end{equation}
	This is the analogue of \eqref{localgeometry} near the endpoints of the crosscuts in the hub.
	\subsection{Proof of \Cref{main}}
	\begin{proof}[Proof of \Cref{main}]
		Since the main analytical and topological arguments are essentially the same as those used in the case $N=3$, we present only the modifications needed to extend the construction to arbitrary $N\geq 3$.\medskip\\
		\textbf{Step 1:} Construction of the interaction matrix and its spectral properties.\medskip\\
		This is the step in which our argument differs most significantly from the proof of \Cref{main3disconnected}. In the case $N=3$, we explicitly computed the second eigenvector of the interaction matrix $M$. Here, instead, we adopt a different approach based on the Perron--Frobenius theorem, which allows us to establish the desired spectral properties without explicitly computing the full spectrum.\\
		Define the interaction matrix $A$ by
		$$
		A_{ij}:=\E_s(\phi_i^R,\phi_j^R)
		 , \qquad i,j=1,\dots,m  ,
		$$
		and
		$$
		A_{(m+1)(m+1)}:=\E_s(\phi_0^R,\phi_0^R)
		 , \quad
		A_{i(m+1)}=A_{(m+1)i}:=\E_s(\phi_i^R,\phi_0^R)
		 , \qquad i=1,\dots,m  .
		$$
		We choose the hub radius $r_R$ so that
		\begin{equation}\label{energyphi0}
			\E_s(\phi_0^R,\phi_0^R)=\lambda_B+R^{-p}d  ,
		\end{equation}
		where $d\in\mathbb R$ is independent of $R$ and will be chosen below.
		Since the first eigenvalue scales as
		$$
		\lambda_1(B_r)=r^{-2s}\lambda_B  ,
		$$
		for $R$ sufficiently large, \eqref{energyphi0} uniquely determines
		\begin{equation*}
			r_R=\left(\frac{\lambda_B}{\lambda_B+R^{-p}d}\right)^{\frac{1}{2s}}  ,
		\end{equation*}
		which yields
		\begin{equation}\label{rRO}
			r_R=1+O(R^{-p})  .
		\end{equation}
		
		We now compute the interaction between $B_i^R$ and $B_0^R$. Proceeding as in Step~1 of the proof of \Cref{main3disconnected}, with the change of variables $x=Rz_i+\xi$, $y=Rz_0+r_R\eta$, $\xi,\eta\in B$, we obtain
			$$
			\E_s(\phi_i^R,\phi_0^R)
			=-C_{2,s}r_R R^{-p}\int_B\int_B
			\frac{\phi(\xi)\phi(\eta)}
			{\left|z_i-z_0+R^{-1}(\xi-r_R\eta)\right|^p}\,d\eta\,d\xi  .
			$$
			Since $|\xi-r_R\eta|/R\leq C/R$ by \eqref{rRO}, the same mean value theorem argument yields
			\begin{equation*}
				\E_s(\phi_i^R,\phi_0^R)
				=-C_{2,s}r_R R^{-p}m_\phi^2|z_i-z_0|^{-p}+O(R^{-p-1})  .
		\end{equation*}
		Since, by \eqref{rRO} and the fact that $p=2+2s>1$, we have
		$$
		R^{-p}(r_R-1)=O(R^{-2p})=o(R^{-p-1})  ,
		$$
		we can rewrite the above expansion as
		\begin{equation}\label{energyphiiphi0}
			\E_s(\phi_i^R,\phi_0^R)
			=-R^{-p}\beta_i+O(R^{-p-1})  ,
		\end{equation}
		where
		\begin{equation}\label{b_i}
			\beta_i\coloneq C_{2,s}m_\phi^2|z_i-z_0|^{-p}
			 , \qquad i=1,\dots,m  .
		\end{equation}
		
		Finally, the interactions among the leaves have the same expansion
		as in the case $N=3$.\\
		Thus, setting
		$$
		K_{ii}:=0  , \quad
		K_{ij}:=-C_{2,s}m_\phi^2|z_i-z_j|^{-p}\quad (i\neq j)
		 , \quad i,j=1,\dots,m  ,
		$$
		and writing $\beta=(\beta_1,\dots,\beta_m)^\top$, from \eqref{energyphij}, \eqref{interdisks}, \eqref{energyphi0} and \eqref{energyphiiphi0}, for every fixed $T$ we obtain
		\begin{equation*}
			A=\lambda_B I_{m+1}+R^{-p}M_T+O(R^{-p-1})  ,
		\end{equation*}
		where
		\begin{equation*}
			M_T=
			\begin{pmatrix}
				K & -\beta\\
				-\beta^\top & d
			\end{pmatrix}  .
		\end{equation*}
		
		We now show that $d$ and $T$ can be chosen so that $M_T$ has a simple second eigenvalue with an associated eigenvector exhibiting the sign pattern $(+,\dots,+,-)$.
		
		Let
		\begin{equation*}
			\sigma(K)=\{\sigma_i\}_{i=1}^m  ,
		\end{equation*}
		where
		$$
		\sigma_1\leq \sigma_2\leq\dots\leq\sigma_m
		$$
		are the ordered eigenvalues of $K$, counted with multiplicity.
			
		The matrix $-K$ is symmetric, entrywise nonnegative and irreducible. By the Perron--Frobenius theorem, $\sigma_1=-\rho(-K)<0$ is simple, where $\rho$ denotes the spectral radius. Moreover, there is a unit vector $v\in\R^m$ with strictly positive components such that
		\begin{equation*}
			Kv=\sigma_1 v  .
		\end{equation*}
		To choose $d$, take an orthonormal eigenbasis $v^{(1)}=v,v^{(2)},\ldots,v^{(m)}$ of $K$. For $\sigma_1<t<\sigma_2$, we have
		$$
		(tI-K)^{-1}=\frac{vv^\top}{t-\sigma_1}
		+\sum_{j=2}^m\frac{v^{(j)}(v^{(j)})^\top}{t-\sigma_j}.
		$$
		Since the sum stays bounded as $t\downarrow\sigma_1$, we have
		$$
		\lim_{t\downarrow\sigma_1}(t-\sigma_1)(tI-K)^{-1}=vv^\top .
		$$
		Hence, since every entry of $vv^\top$ is strictly positive, there is an $\eps>0$ such that $(tI-K)^{-1}$ is entrywise positive for $\sigma_1<t<\sigma_1+\eps$. We take $\sigma_1+\varepsilon<\min\{\sigma_2,0\}$ and fix $d\in(\sigma_1,\sigma_1+\eps)$.
	
		Write $\nu_1(T)\leq\cdots\leq\nu_{m+1}(T)$ for the eigenvalues of $M_T$. By \eqref{b_i}, each $\beta_i$ is strictly positive and 
		\begin{equation}\label{normbetato0}
			\norm{\beta}\to0 \quad \text{as }T\to+\infty
		\end{equation}
		and
		$$\norm{M_T-D}_{\mathrm{op}}\to 0 \quad \text{as } T\to+\infty  ,$$
		where $D\coloneq \operatorname{diag}(K,d)$.
		Note that the difference
		$$
		M_T-D=\begin{pmatrix}0&-\beta\\-\beta^\top&0\end{pmatrix}
		$$
		has eigenvalues $\pm\norm{\beta}$ and $0$, so $\norm{M_T-D}_{\mathrm{op}}=\norm{\beta}$. The spectrum of $D$ is $\sigma(K)\cup\{d\}$. Since $\sigma_1<d<\sigma_2$, its eigenvalues in nondecreasing order are
		\begin{equation}\label{dnotspectrumK}
			\sigma_1<d<\sigma_2\leq\sigma_3\leq\dots\leq\sigma_m .
		\end{equation}
		By Weyl's inequality \eqref{Weyls}, we have
		$$
		|\nu_1(T)-\sigma_1|,\ |\nu_2(T)-d|,\ |\nu_3(T)-\sigma_2|\leq\norm{\beta} ,
		$$
		and therefore, from \eqref{normbetato0} we obtain
		\begin{equation}\label{conveigenvMT}
			\nu_1(T)\to\sigma_1,\qquad \nu_2(T)\to d,\qquad \nu_3(T)\to\sigma_2
			\qquad\text{as } T\to\infty  .
		\end{equation}
		For large $T$, $\nu=\nu_2(T)$ is therefore simple and 
		\begin{equation}\label{nusigma}
			\nu \in (\sigma_1,\sigma_1+\varepsilon).
		\end{equation}
		
		We now prove that an eigenvector associated with $\nu_2(T)$ has the desired sign pattern. Let $q\in\R^{m+1}$ be an eigenvector associated with $\nu$, and write
		$$
		q=
		\begin{pmatrix}
			x\\
			h
		\end{pmatrix}  ,
		$$
		where $x\in\R^m$ and $h\in\R$.\\
		We first observe that $h\neq0$. Indeed, if $h=0$, the eigenvalue equation
		\begin{equation}\label{MTq}
			M_Tq=\nu q
		\end{equation}
		would imply
		$$
		Kx=\nu x  .
		$$
		Since $q\neq0$, this would give $\nu\in\sigma(K)$, contradicting \eqref{nusigma}. Thus, we may normalize $q$ so that $h=-1$ and write
		$$
		q=
		\begin{pmatrix}
			x\\
			-1
		\end{pmatrix}  .
		$$
		Now, substituting the expression for $q$ into \eqref{MTq}, we obtain
		$$
		(\nu I-K)x=\beta  ,
		$$
		which yields
		$$
		x=(\nu I-K)^{-1}\beta  .
		$$
		Since $(\nu I-K)^{-1}$ and $\beta$ are both entrywise positive, we have $x_i>0$ for every leaf $i$.\medskip\\
		\textbf{Step 2:} Extension of the conclusion of \Cref{main3disconnected} to the disconnected configuration of $N$ disks.\medskip\\
		From now on, we fix $T$ sufficiently large so that all
		the conclusions of Step 1 hold. Since the spectral
		approximation argument in the proof of
		\Cref{main3disconnected} relies on the normalization
		$\norm{q}=1$, we henceforth set
		\begin{equation}\label{qnormalized}
			q\coloneq\frac{1}{\sqrt{1+\norm{x}^2}}
			\begin{pmatrix}
				x\\
				-1
			\end{pmatrix}.
		\end{equation}
		
		We can now follow Steps 3--5 as in the proof of \Cref{main3disconnected} to show that $\lambda_2(\Omrz)$ is simple and that the corresponding eigenfunction $u_R^0$ satisfies
		$$
		\N(u_R^0)=N  .
		$$
		The arguments carry over essentially unchanged, except for a few points that require minor adjustments, which we now describe, arising from the fact that the radius of the hub is no longer equal to one. 
		
		We begin with the estimate \eqref{Lr0wrwr}, used in Step 3 to prove \eqref{lambdajminalphaj}.
		For every $w\in \tilde H_0^s(\Omrz)\cap V_R^\bot$, each restriction $w_i$, extended by zero, is orthogonal to $\phi_i^R$ in $L^2(B_i^R)$. Then, the variational characterization \eqref{minmaxcourant1} of $\lambda_2(B_i^R)$, $i=0,\dots,m$, gives
		\begin{equation}\label{Lr0ww1N}
			\sum_{i=0}^m\E_s(w_i,w_i)
			\geq \lambda_2(B)\sum_{i=1}^m\norm{w_i}_{L^2(B_i^R)}^2
			+\lambda_2(B_0^R)\norm{w_0}_{L^2(B_0^R)}^2 .
		\end{equation}
		Since $\lambda_2(B)=\lambda_B+\gamma$, \eqref{eigenvBr0} and \eqref{rRO} yield, for $R$ sufficiently large,
		$$
		\lambda_2(B_0^R)
		=r_R^{-2s}\lambda_2(B)
		=\lambda_2(B)+O(R^{-p})
		\geq\lambda_B+\frac{\gamma}{2} .
		$$
		Thus, the left-hand side of \eqref{Lr0ww1N} is bounded below by $(\lambda_B+\gamma/2)\norm{w}_\Hm^2$. This gives \eqref{Lr0wrwr} with $\gamma/2$ in place of $\gamma$.\\
		We next check that $\norm{W_R}_{\mathrm{op}}=O(R^{-p})$, as in \eqref{normWr}. By \eqref{rRO} and \eqref{distxyN} we obtain, for sufficiently large $R$,
		\begin{equation}\label{distxyNexp}
			|x-y|\geq\frac{R}{2}
			\qquad
			\forall x\in B_i^R,\ y\in B_j^R,
			\quad i\neq j  .
		\end{equation}
		Moreover, \eqref{areaN} and \eqref{rRO} imply that, for some $R_0>0$,
		\begin{equation}\label{areaunifboundedN}
			\sup_{R\geq R_0} \max_{0\leq i\leq m}|B_i^R|<+\infty  .
		\end{equation}
		Thus, \eqref{distxyNexp} and \eqref{areaunifboundedN} allow us to repeat the estimates leading to \eqref{normWr}, using them in place of \eqref{distxy} and \eqref{area}, respectively.\smallskip\\
		\indent Consequently, we can repeat the arguments of Step 3 in the present setting, obtaining
		$$
		\lambda_j(\Omrz)=\lambda_B+R^{-p}\nu_j(T)+O(R^{-p-1}),
		\qquad j=1,2,3.
		$$
		In particular, the simplicity of $\nu_2(T)$ established in Step 1 implies that $\lambda_2(\Omrz)$ is simple for sufficiently large $R$.
		
		Let $u_R^0$ be a normalized second eigenfunction. Write $c(R)$ for its vector of ground-state coefficients, in the order $1,\ldots,m,0$. Repeating the argument of Step 4,
		with $M_T$ in place of $M$ and $\mathbb R^{m+1}$ in place of $\mathbb R^3$, we thus obtain \eqref{approx}, after choosing the sign of $u_R^0$. In particular, $\norm{c(R)-q}=O(R^{-1})$, where the implicit constant may depend on $T$ and $m$.\\
		Because of this dependence, $T$ has to be fixed before $R$ is chosen. Indeed, recalling \eqref{conveigenvMT} and \eqref{normbetato0}, we have $\nu \to d$ and $\norm{\beta}\to 0$ as $T\to +\infty$. Since, from \eqref{dnotspectrumK}, $d \notin \sigma(K)$, for $T$ sufficiently large we have $\dist(\nu,\sigma(K))\geq\frac12\dist(d,\sigma(K))$, and therefore
		$$
		\norm{x}=\norm{(\nu I-K)^{-1}\beta}\leq\frac{2\norm{\beta}}{\dist(d,\sigma(K))}\to0\qquad\text{as } T\to+\infty.
		$$
		Hence, from \eqref{qnormalized} it follows that the positive components of $q$ tend to zero as $T\to+\infty$. However, since $T$ has been fixed, we have
		$$
		q_*\coloneq\min_{0\leq i\leq m}|q_i|>0,
		$$
		where $q_*$ is independent of $R$.
		We may therefore take $R$ so large that
		\begin{equation}\label{cRq*}
		\norm{c(R)-q}<\frac{q_*}{2}.
		\end{equation}
		Consequently, the coefficients $c_i(R)$ have the same
		signs as the corresponding components of $q$.\smallskip\\
		\indent Finally, we consider the modification needed in Step 5. On the hub, applying $Q_0$ to \eqref{eqrestr} gives \eqref{eqrestr2} for $i=0$.  Since $\norm{\phi_0^R}_1=r_R\norm{\phi}_1$ and $\norm{\phi_0^R}_\infty=r_R^{-1}\norm{\phi}_\infty$, the bound \eqref{normQiFi} holds there as well.\\
		However, the disk $B_0^R$ is not a translate of $B$, so translation invariance alone does not give constants independent of $R$. We therefore rescale the hub to the unit disk. By \eqref{rRO}, we may assume $r_R\leq2$. For $y\in\R^2$, set
		$$
		\widehat w_0(y)\coloneq w_0(Rz_0+r_Ry)  ,
		$$
		which vanishes outside $B$. Then $\widehat w_0$ satisfies
		$$
		(-\lap)^s\widehat w_0=r_R^{2s}\lambda_2(\Omrz)\widehat w_0+\widehat f_0 \quad\text{in } B  ,
		\qquad
		\widehat f_0(y)\coloneq r_R^{2s}(Q_0F_0)(Rz_0+r_Ry)  ,
		$$
		where
		$$
		r_R^{2s}\lambda_2(\Omrz)\leq2^{2s}\Lambda
		\quad\text{and}\quad
		\norm{\widehat f_0}_{L^\infty(B)}\leq2^{2s}\norm{Q_0F_0}_{L^\infty(B_0^R)}  .
		$$
		The constants in \cite[Proposition 1.1]{RosOtonSerra2014} and \cite[Theorem 1.2]{RosOtonSerra2014} depend only on $s$ and on $B$. Hence, repeating the derivation of \eqref{normwi} in Step 5 with $\Lambda$ replaced by $2^{2s}\Lambda$, and then applying \cite[Theorem 1.2]{RosOtonSerra2014}, we obtain
		$$
		\norm{\widehat w_0}_{L^\infty(B)}\leq C\big(\norm{\widehat w_0}_{L^2(B)}+\norm{\widehat f_0}_{L^\infty(B)}\big)
		$$
		and
		$$
		\norm[\Big]{\frac{\widehat w_0}{d_B^s}}_{C^\alpha(\overline B)}\leq C\norm[\big]{r_R^{2s}\lambda_2(\Omrz)\widehat w_0+\widehat f_0}_{L^\infty(B)}  ,
		$$
		where $d_B\coloneq\dist(\cdot,\R^2\setminus B)$, and $\rho$, $\alpha$ and $C$ are independent of $R$.
		
		We now scale back to $B_0^R$. Write $x=Rz_0+r_Ry$ and set $d_0\coloneq\dist(\cdot,\R^2\setminus B_0^R)$, so that $d_0(x)=r_Rd_B(y)$. The change of variables gives
		$$
		\norm{\widehat w_0}_{L^\infty(B)}=\norm{w_0}_{L^\infty(B_0^R)}  ,
		\qquad
		\norm{\widehat w_0}_{L^2(B)}=r_R^{-1}\norm{w_0}_{L^2(B_0^R)}  ,
		$$
		and
		$$
		\frac{w_0(x)}{d_0^s(x)}=r_R^{-s}\frac{\widehat w_0(y)}{d_B^s(y)}  ,
		\qquad
		\Big[\frac{w_0}{d_0^s}\Big]_{C^\alpha(\overline{B_0^R})}=r_R^{-s-\alpha}\Big[\frac{\widehat w_0}{d_B^s}\Big]_{C^\alpha(\overline B)}  .
		$$
		Thus, scaling back only introduces the factors $r_R^{-1}$, $r_R^{2s}$, $r_R^{-s}$ and $r_R^{-s-\alpha}$, which are bounded uniformly in $R$ since $r_R\to1$. We conclude that \eqref{normwi} and \eqref{estnormwidis} hold for $i=0$, with constants independent of $R$.\smallskip\\
		\indent Finally, we transfer the sign pattern of $q$ to $u_R^0$. On each leaf, \eqref{hopfprinc} holds with the same constant $c_0$. On the hub, since $\phi_0^R(x)/d_0^s(x)=r_R^{-1-s}\phi(y)/d_B^s(y)$ with $x=Rz_0+r_Ry$, and $r_R\to1$, the quotient $\phi_0^R/d_0^s$ is bounded below on $\overline{B_0^R}$ by a positive constant independent of $R$. Combining these bounds with \eqref{estnormwidis} for $i=0,\dots,m$, with \eqref{cRq*} and with the sign pattern of $q$ established in Step 1, the argument at the end of Step 5 shows that, for sufficiently large $R$,
		$$
		\frac{u_R^0}{d_i^s}>0 \quad\text{on } \overline{B_i^R}  ,\quad i=1,\dots,m  ,
		\qquad\text{and}\qquad
		\frac{u_R^0}{d_0^s}\leq -\kappa<0 \quad\text{on } \overline{B_0^R}  ,
		$$
		for some $\kappa>0$ independent of $R$. In particular,
		$$
		u_R^0>0 \quad\text{in } B_i^R  ,\quad i=1,\dots,m  ,
		\qquad\text{and}\qquad
		u_R^0<0 \quad\text{in } B_0^R  .
		$$
		Since the disks are pairwise disjoint, they are exactly the ordinary nodal domains of $u_R^0$, and therefore
		$$
		\N(u_R^0)=m+1=N  .
		$$
		This completes the proof for the disconnected configuration.\medskip\\
		\textbf{Step 3:} Conclusion for the connected configuration.\medskip\\
		Fix $R$ as above. We now pass from the disconnected domain $\Omrz$ to the connected domain $\Om_{R,\delta}$. The argument is exactly the same as in the proof of \Cref{main3} in \Cref{Proofofmain3}.
		In particular, the spectral convergence \eqref{conveigenvalues}, the convergence
		of the corresponding eigenfunctions \eqref{conveigenfunctions} and the interior uniform convergence \eqref{interioruniformconv} follow
		without modifications. In particular, since $\lambda_1(\Omrz)<\lambda_2(\Omrz)<\lambda_3(\Omrz)$ by Step 2, $\lambda_2(\Omrd)$ is simple for all sufficiently small $\delta$.
		
		The only difference concerns the number of separating
		crosscuts. In the present configuration, we consider
		$$
		\Sigma=\bigcup_{i=1}^{m-1}\Sigma_i  .
		$$
		By the local geometry property \eqref{localgeometryN},
		the same boundary regularity argument as in the case
		$N=3$ shows that, for sufficiently small $\delta>0$,
		$$
		u_{R,\delta}<0
		\quad \text{on } \Sigma\cap\Om_{R,\delta}  .
		$$
		Fix points $x_i\in B_i^R$, $i=1,\dots,m$. By \eqref{interioruniformconv}, $u_{R,\delta}(x_i)>0$ for sufficiently small $\delta$. Since every path joining two distinct leaves must intersect $\Sigma$, these $m$ points belong to distinct positive nodal domains. Moreover, by \eqref{interioruniformconv}, for sufficiently small $\delta$ we have $u_{R,\delta}(x_0)<0$ at any fixed point $x_0\in B_0^R$. Hence, $u_{R,\delta}$ also possesses at least one negative nodal domain.
		Consequently,
		$$
		\N(u_{R,\delta})\geq m+1=N  ,
		$$
		for all sufficiently small $\delta$. Since $\Omrd$ is a smooth, bounded, simply connected domain by construction, and $\lambda_2(\Omrd)$ is simple, this completes the proof of \Cref{main}.
	\end{proof}
	
	\section*{AI Statement} 
	During the preparation of this work, the authors used ChatGPT (OpenAI) to assist with language polishing and grammar checking
	of the manuscript, to perform certain lengthy algebraic and computational calculations, and to help prepare the figures. All AI-assisted output, including all calculations and figures, was independently checked and verified by the authors. The authors reviewed and edited the entire manuscript and take full responsibility for the
	accuracy and integrity of the content of this publication.
	
	\section*{Acknowledgements}
	A. Enciso has received funding from the European Research Council (ERC) under the European Union's Horizon 2020 research and innovation programme through the grant agreement 862342. He is also partially supported by the MCIN/AEI grants CEX2023-001347-S, RED2022-134301-T and PID2022-136795NB-I00.
	
	

\begin{thebibliography}{10}
		\bibitem{AndrewsChen}
		B. Andrews and S. Chen,
		\emph{Counterexample to the second eigenfunction having one zero for a non-local Schr\"odinger operator}, J. Differential Equations \textbf{484} (2026), 114750.
		
		\bibitem{BenediktBobkovDharaGirg}
		J. Benedikt, V. Bobkov, R. N. Dhara and P. Girg,
		\emph{Nonradiality of second eigenfunctions of the fractional Laplacian in a ball},
		Proc. Amer. Math. Soc. \textbf{150} (2022), no.~12, 5335--5348.
		
		\bibitem{BrascoParini}
		L. Brasco and E. Parini, \emph{The second eigenvalue of the fractional $p$-Laplacian},
		Adv. Calc. Var. \textbf{9} (2016), no. 4, 323--355.
		
			\bibitem{CourantHilbert1953}
		R. Courant and D. Hilbert, \emph{Methods of Mathematical Physics},
		Vol. I, Interscience Publishers, New York, 1953.
		
		\bibitem{Frank}
		R. L. Frank, \emph{Nodal domains of fractional Schr\"odinger operators},
		Problem~(xvi) in \emph{Geometric Aspects of Spectral Theory}, Oberwolfach Report No.~33/2012, 2070--2071.
		
		\bibitem{GrecoServadei}
		A. Greco and R. Servadei, \emph{Hopf's lemma and constrained radial symmetry for the fractional Laplacian},
		Math. Res. Lett. \textbf{23} (2016), no. 3, 863--885.
		
		\bibitem{McLean}
		W. McLean, \emph{Strongly Elliptic Systems and Boundary Integral Equations}, Cambridge University Press, Cambridge, 2000.
		
		\bibitem{Pleijel}
		{\AA}. Pleijel, \emph{Remarks on Courant's nodal line theorem},
		Comm. Pure Appl. Math. \textbf{9} (1956), 543--550.
		
		\bibitem{RosOtonSerra2014}
		X. Ros-Oton and J. Serra, \emph{The Dirichlet problem for the fractional Laplacian: regularity up to the boundary},
		J. Math. Pures Appl. (9) \textbf{101} (2014), no. 3, 275--302.
		
		\bibitem{RosOtonSerra2017}
		X. Ros-Oton and J. Serra, \emph{Boundary regularity estimates for nonlocal elliptic equations in $C^1$ and $C^{1,\alpha}$ domains},
		Ann. Mat. Pura Appl. (4) \textbf{196} (2017), no. 5, 1637--1668.
		
		\bibitem{ServadeiValdinoci}
		R. Servadei and E. Valdinoci, \emph{Weak and viscosity solutions of the fractional Laplace equation},
		Publ. Mat. \textbf{58} (2014), no. 1, 133--154.
		
	\end{thebibliography}
\end{document}